\documentclass[11pt,a4paper]{article}
\usepackage[T1]{fontenc}
\usepackage{extarrows}
\usepackage{tikz-cd}
\usepackage{lmodern}
\usepackage[utf8]{inputenc}
\usepackage[english]{babel}
\usepackage[margin=28mm]{geometry}
\usepackage{amsmath,amssymb,amsthm,mathtools}
\usepackage{booktabs,tabularx,array}
\usepackage[hidelinks]{hyperref}
\usepackage[expansion=false]{microtype}

\newcommand{\ji}{\mathrm{J}}

\newcommand{\G}{{\mathfrak{g}}}
\newcommand{\m}{\mathfrak m}

\newcommand{\kalg}{\mathfrak k}
\newcommand{\h}{{\mathfrak{h}}}
\newcommand{\s}{{\mathfrak{s}}}

\newcommand{\esp}{\quad\mbox{and}\quad}

\newcommand{\V}{{\mathcal V}}

\newcommand{\prs}{\langle\;,\;\rangle}

\newcommand{\too}{\longrightarrow}

\def\br{[\;,\;]}

\newcommand{\X}{{\mathcal X}}

\newcommand{\Lu}{{\mathrm{L}}}
\newcommand{\Ru}{{\mathrm{R}}}

\newcommand{\ric}{{\mathrm{ric}}}

\newcommand{\B}{{\cal B}}

\newcommand{\D}{{\cal D}}

\newcommand{\na}{\nabla}

\newcommand{\al}{\alpha}
\newcommand{\be}{\beta}

\newcommand{\De}{\Delta}

\newtheorem{conjecture}{Conjecture}[section]
\newtheorem{theorem}{Theorem}[section]
\newtheorem{proposition}{Proposition}[section]

\newtheorem{lemma}[theorem]{Lemma}
\newtheorem{corollary}[theorem]{Corollary}
\theoremstyle{definition}

\theoremstyle{remark}
\newtheorem{remark}[theorem]{Remark}

\numberwithin{equation}{section}
\allowdisplaybreaks
\title{Ricci-Flat Compact Homogeneous Lorentzian Manifolds: Structural Results and Flatness in Dimensions up to Six }
\author{M.~Boucetta}
\date{email: m.boucetta@uca.ac.ma\\
	Cadi-Ayyad University}

\begin{document}
	\maketitle

	\begin{abstract}

		In his study of compact homogeneous Lorentzian manifolds,
		G\"unther raised the question of whether, as in the
		Riemannian case, Ricci-flatness necessarily implies
		flatness. The main purpose of this paper is to develop
		a structural approach to this question. We establish
		several dimension-independent results concerning the
		center and the derived subspace of the projected Lie
		bracket, invariant Killing vector fields, and the
		algebraic structure of the three-form associated with
		the projected bracket.
		
		As an application, we prove that every compact connected
		homogeneous Ricci-flat Lorentzian manifold of dimension
		at most six is flat. While the structural results alone
		suffice in dimensions at most five, the six-dimensional
		case requires an additional result of independent
		interest: the Lie group $\mathrm{SU}(2)\times\mathrm{SU}(2)$
		admits no left-invariant Ricci-flat Lorentzian metric.
		We also outline in the concluding section how our
		methods can be extended to settle the conjecture in
		dimension seven. These results provide a foundation
		for further investigations of the conjecture in
		arbitrary dimension.
	\end{abstract}
	
	

	\section{Introduction}\label{section1}
	
	A classical theorem of Alekseevskii and Kimel'fel'd \cite{Alekseevsky} asserts that every
	homogeneous Ricci-flat Riemannian manifold is flat. In the compact
	Riemannian setting, this rigidity can be understood through Bochner's
	technique: when the Ricci tensor vanishes, every Killing vector field
	is parallel. Homogeneity then provides sufficiently many parallel
	vector fields to force the vanishing of the full curvature tensor.
	
	The situation is substantially different in Lorentzian geometry. The
	indefinite signature prevents the direct use of the same positivity
	argument, and there exist nonflat Ricci-flat homogeneous Lorentzian
	manifolds. Certain Cahen--Wallach symmetric spaces \cite{CahenWallach}, for instance,
	provide explicit examples. These spaces are noncompact, and it is
	therefore natural to ask whether the simultaneous assumptions of
	compactness and homogeneity restore the rigidity of the Riemannian
	case.
	
	In his study of compact homogeneous Lorentzian manifolds, G\"unther
	raised precisely this question. He also established a fundamental
	reduction: if a compact homogeneous Ricci-flat Lorentzian manifold
	is not flat, then its full isometry group is compact (see
	\cite[Corollary~3.1]{Gunther}). Thus the search for nonflat examples can
	be restricted to homogeneous spaces of compact Lie groups. We
	formulate the question raised by G\"unther as the following conjecture.
	
	\begin{conjecture}[Compact homogeneous flatness conjecture]\label{conj1}
		Every compact connected homogeneous Ricci-flat Lorentzian manifold
		is flat.
	\end{conjecture}
	
	The main purpose of this paper is to develop a structural approach
	to this conjecture. We establish several results that hold without
	any restriction on the dimension and provide algebraic obstructions
	to the existence of nonflat examples. As an application of these
	results, we prove the following theorem.
	
	\begin{theorem}\label{main}
		Every compact connected homogeneous Ricci-flat Lorentzian manifold
		of dimension at most six is flat.
	\end{theorem}
	
	Our approach rests on a general study of the Ricci tensor of invariant
	metrics on compact reductive homogeneous spaces. By G\"unther's theorem,
	in the nonflat case we may write the manifold as $G/K$, where $G$ is
	compact and connected. Passing, if necessary, to a finite homogeneous
	covering, we may also assume that $K$ is connected. Fix an
	$\operatorname{Ad}(G)$-invariant positive definite inner product $Q$
	on $\mathfrak g$, and consider the $Q$-orthogonal reductive decomposition
	\[
	\mathfrak g=\mathfrak k\oplus\mathfrak m,
	\qquad
	\mathfrak m=\mathfrak k^{\perp_Q}.
	\]
	Every $G$-invariant Lorentzian metric on $G/K$ is represented by an
	invertible, $Q$-self-adjoint, $\operatorname{Ad}(K)$-equivariant
	endomorphism $P$ of $\mathfrak m$ having exactly one negative
	eigenvalue, counted with multiplicity, through
	\[
	\langle X,Y\rangle=Q(PX,Y),\qquad X,Y\in\mathfrak m.
	\]
	
	Although the projected bracket $[\cdot,\cdot]_{\mathfrak m}$ need not
	satisfy the Jacobi identity, it makes $\mathfrak m$ into an
	anticommutative algebra with invariant Euclidean inner product $Q$.
	This observation allows us to express the Ricci tensor as
	\[
	\operatorname{ric}(X,Y)
	=\operatorname{ric}^{0}(X,Y)+Q(CX,Y),
	\]
	where $\operatorname{ric}^{0}$ is the algebraic Ricci tensor of the
	associated metric anticommutative algebra and $C$ is the
	$Q$-positive semidefinite Casimir operator of the isotropy
	representation. Under Ricci-flatness, the bilinear form
	$\operatorname{ric}^{0}$ must therefore be negative semidefinite.
	This necessary condition is central to our approach.
	
	We first establish several equivalent characterizations of flatness,
	in particular in terms of the existence of a $G$-invariant timelike
	Killing vector field. We then investigate the center $Z(\mathfrak m)$
	and the derived subspace
	$
	\mathcal D(\mathfrak m)=[\mathfrak m,\mathfrak m]_{\mathfrak m}
	$
	of the projected bracket. We show that
	$
	Z(\mathfrak m)=Z(\mathfrak g)\cap\mathfrak m
	$
	and that, in the nonflat Ricci-flat case, $Z(\mathfrak m)$ is Euclidean
	whereas $\mathcal D(\mathfrak m)$ is nondegenerate and Lorentzian.
	A further obstruction concerns the three-form
	\[
	\phi(X,Y,Z)=Q([X,Y]_{\mathfrak m},Z),
	\qquad X,Y,Z\in\mathcal D(\mathfrak m),
	\]
	which completely determines the projected bracket on
	$\mathcal D(\mathfrak m)$. We prove that, whenever
	$\dim\mathcal D(\mathfrak m)\geq5$, the three-form $\phi$ admits no
	nonzero one-form as an exterior factor. Taken together, these results
	imply that any nonflat Ricci-flat example must satisfy
	$\dim\mathcal D(\mathfrak m)\geq6$. In particular, they establish
	Theorem~\ref{main} in dimensions at most five, without requiring a
	classification of homogeneous spaces or invariant Lorentzian metrics.
	
	In dimension six, the preceding structural restrictions, combined
	with an analysis of the isotropy representation, reduce the problem
	to the study of left-invariant Lorentzian metrics on the compact
	semisimple Lie group $\mathrm{SU}(2)\times\mathrm{SU}(2)$, up to a
	finite homogeneous covering. We establish the following nonexistence
	result, which is of independent interest.
	
	\begin{theorem}\label{main1}
		The Lie group $\mathrm{SU}(2)\times\mathrm{SU}(2)$ admits no
		left-invariant Ricci-flat Lorentzian metric.
	\end{theorem}
	
	The study of left-invariant Einstein metrics on
	$\mathrm{SU}(2)\times\mathrm{SU}(2)$ has attracted
	considerable attention in the Riemannian setting;
	see \cite{BelgunCortesHauptLindemann} and the recent
	classification in \cite{GuQi2026}.
	In contrast, the present work addresses a nonexistence
	problem in Lorentzian signature.
	
	Unlike the corresponding Riemannian problem, the indefinite Einstein
	equations do not admit an immediate positivity argument. Moreover,
	an arbitrary left-invariant Lorentzian metric on
	$\mathrm{SU}(2)\times\mathrm{SU}(2)$ may couple its two simple ideals,
	and this coupling must be retained in the analysis. Our proof uses
	the index-one condition, suitable changes of basis, and the
	stationarity of scalar curvature under invariant metric variations.
	The resulting algebraic approach completes the proof of
	Theorem~\ref{main} and provides a method for investigating related
	problems on compact semisimple Lie groups.
	
	The methods developed here can be pushed further. We have also
	obtained an affirmative answer to the conjecture in dimension seven.
	Since the proof is substantially longer and involves more technical
	computations, we only outline its main steps in the concluding
	section. Our emphasis throughout is on the structural obstructions
	that may contribute to a resolution of the conjecture in arbitrary
	dimension.
	
	It is also natural to consider the following related nonexistence
	conjecture, formulated entirely within the theory of compact
	homogeneous spaces. The importance of studying invariant pseudo-Riemannian
	Einstein metrics on quotients of compact semisimple
	Lie groups is also highlighted by the structural
	results of Globke and Nikolayevsky \cite{Globke}.
	
	\begin{conjecture}[Semisimple transitive group conjecture]\label{conj2}
		Let $G$ be a compact connected semisimple Lie group and $K\subset G$
		a closed subgroup. Then $G/K$ admits no $G$-invariant Ricci-flat
		Lorentzian metric.
	\end{conjecture}
	
	Conjecture~\ref{conj2} follows from Conjecture~\ref{conj1}. Indeed,
	as we shall see, every Killing vector field on a compact connected
	flat Lorentzian manifold is parallel, so the identity component of
	its isometry group is abelian. A connected semisimple Lie group
	cannot act transitively by isometries on a positive-dimensional
	manifold whose identity component of the isometry group is abelian.
	Consequently, Theorem~\ref{main} establishes Conjecture~\ref{conj2}
	in dimensions at most six. Its formulation is nevertheless useful,
	as it isolates the semisimple obstruction already visible in the
	six-dimensional case.
	
	\paragraph{Organization of the paper.}
	Section~\ref{section2} establishes general Ricci curvature formulas
	for metric anticommutative algebras endowed with an invariant
	Euclidean inner product and applies them to compact reductive
	homogeneous spaces. Section~\ref{section3} develops the general
	structural properties of compact homogeneous Ricci-flat Lorentzian
	manifolds and uses them to establish flatness in dimensions at most
	five. Section~\ref{section4} treats dimension six, including the
	homogeneous reduction and the nonexistence theorem for left-invariant
	Ricci-flat Lorentzian metrics on
	$\mathrm{SU}(2)\times\mathrm{SU}(2)$. The concluding section outlines
	the proof in dimension seven and discusses possible directions for
	extending the structural approach to higher dimensions.

	\section{Ricci curvature of compact reductive homogeneous spaces}\label{section2}

	In this section, we establish some useful formulas for the Ricci tensor
	of compact homogeneous Lorentzian spaces. To this end, we first study
	the Ricci tensor of pseudo-Euclidean anticommutative algebras endowed
	with an invariant Euclidean inner product, without assuming the Jacobi
	identity.
	
	Let $(\mathfrak h,\br)$ be a finite-dimensional real anticommutative
	algebra endowed with an invariant Euclidean inner product $Q$, i.e.,
	\[
	Q([X,Y],Z)+Q(Y,[X,Z])=0
	\qquad\text{for all }X,Y,Z\in\h.
	\]
	Let $\prs$ be a nondegenerate symmetric bilinear form of arbitrary
	signature on $\h$, and let $P$ be the invertible $Q$-self-adjoint
	endomorphism defined by $\langle X,Y\rangle=Q(PX,Y)$.
	For any endomorphism $F$ of $\h$, we denote by $F^*$ and $F^T$
	its adjoints with respect to $\prs$ and $Q$, respectively. Thus
	$
	F^*=P^{-1}F^TP.
	$
	
	The Levi-Civita product of $(\h,\br,\prs)$ is the bilinear product
	$\Lu:\h\times\h\too\h$   defined by the Koszul formula
	\begin{equation}
		2\langle \Lu_XY,Z\rangle
		=\langle [X,Y],Z\rangle+\langle [Z,X],Y\rangle
		+\langle [Z,Y],X\rangle.
	\end{equation}
	We denote by $\Lu_X$ and $\Ru_X$ the corresponding left and right
	multiplications, respectively, and by $D_X$ the endomorphism defined by
	$D_XY=[X,Y]$. Thus
	\[
	\Lu_XY=X\cdot Y,\qquad \Ru_XY=Y\cdot X,\qquad
	\Lu_X^*=-\Lu_X,\qquad D_X=\Lu_X-\Ru_X.
	\]
	For any $X\in\h$, the endomorphism $\ji_X$ defined by
	$\ji_XY=D_Y^*X$ is skew-adjoint with respect to $\prs$.
	Moreover, the invariance of $Q$ yields
	\[
	\ji_X=P^{-1}D_{PX}.
	\]
	We define the curvature and Ricci tensors of $(\h,\br,\prs)$ by
	\[
	\mathcal R(X,Y)=[\Lu_X,\Lu_Y]-\Lu_{[X,Y]},\qquad
	\operatorname{ric}^0(X,Y)
	=\operatorname{tr}(Z\mapsto\mathcal R(Z,X)Y).
	\]
	
	\begin{proposition}[Ricci formulas for anticommutative algebras]
		\label{prop:ricci-anticommutative}
		The following assertions hold.
		\begin{enumerate}
			\item For all $X,Y\in\mathfrak h$,
			\begin{equation}\label{eq:anti-ric-right}
				\operatorname{ric}^0(X,Y)=-\operatorname{tr}(\Ru_X\Ru_Y).
			\end{equation}
			\item For all $X,Y\in\mathfrak h$,
			\begin{equation}\label{eq:anti-ric-adjoint}
				\operatorname{ric}^0(X,Y)
				=-\tfrac12\operatorname{tr}(D_XD_Y)
				-\tfrac12\operatorname{tr}(D_X^*D_Y)
				-\tfrac14\operatorname{tr}(\ji_X\ji_Y).
			\end{equation}
			\item Let $(e_1,\ldots,e_n)$ be a $Q$-orthonormal eigenbasis of $P$,
			with $Pe_i=\lambda_i e_i$, and put
			$\phi_{ijk}=Q([e_i,e_j],e_k)$. Then
			\begin{equation}\label{eq:anti-ric-diagonal}
				\operatorname{ric}^0(e_i,e_i)
				=\frac12\sum_{j<k}
				\frac{\lambda_i^2-(\lambda_j-\lambda_k)^2}
				{\lambda_j\lambda_k}\,\phi_{ijk}^2.
			\end{equation}
		\end{enumerate}
		Moreover, if $\prs$ is Euclidean and $[\h,\h]=\h\ne\{0\}$,
		then $\ric^0(u,u)>0$ for every nonzero eigenvector $u$ of $P$
		associated with its largest eigenvalue.
	\end{proposition}
	
	\begin{proof}
		Since $D_X^T=-D_X$ and $\Lu_X^*=-\Lu_X$, we have
		$\operatorname{tr}(D_X)=\operatorname{tr}(\Lu_X)=0$ and hence
		$\operatorname{tr}(\Ru_X)=0$ for all $X\in\h$.
		The proofs of the first two identities are the same as in the
		unimodular Lie algebra case (see \cite[Equation~(2) and
		Proposition~2.1]{BoucettaTibssirte2020}), since the computations
		do not use the Jacobi identity. For completeness, we briefly
		recall the argument.
		
		Using $D_X=\Lu_X-\Ru_X$, we obtain
		\[
		\mathcal R(Z,X)Y
		=\Ru_{X\cdot Y}Z+[\Ru_Y,\Lu_X]Z-\Ru_Y\Ru_XZ.
		\]
		Taking traces and using $\operatorname{tr}(\Ru_{X\cdot Y})=0$
		gives \eqref{eq:anti-ric-right}. On the other hand, the Koszul
		formula gives
		\[
		2\Ru_X=-(D_X+D_X^*+\ji_X).
		\]
		Since the trace of the product of a self-adjoint and a skew-adjoint
		endomorphism vanishes, substituting this expression into
		\eqref{eq:anti-ric-right} and expanding the trace yields
		\eqref{eq:anti-ric-adjoint}.
		
		To prove the third identity, note that the invariance of $Q$ implies
		that $\phi_{ijk}$ is totally antisymmetric. Since
		$\langle e_i,e_j\rangle=\lambda_i\delta_{ij}$,
		the Koszul formula gives
		\[
		\Ru_{e_i}e_j=\Lu_{e_j}e_i
		=-\frac12\sum_k
		\frac{\lambda_i+\lambda_k-\lambda_j}{\lambda_k}\phi_{ijk}e_k.
		\]
		Using $\phi_{ikj}=-\phi_{ijk}$, we deduce from
		\eqref{eq:anti-ric-right} that
		\begin{align*}
			\operatorname{ric}^0(e_i,e_i)
			&=-\operatorname{tr}(\Ru_{e_i}^2)\\
			&=\frac14\sum_{j,k}
			\frac{(\lambda_i+\lambda_k-\lambda_j)
				(\lambda_i+\lambda_j-\lambda_k)}{\lambda_j\lambda_k}
			\phi_{ijk}^2\\
			&=\frac12\sum_{j<k}
			\frac{\lambda_i^2-(\lambda_j-\lambda_k)^2}
			{\lambda_j\lambda_k}\,\phi_{ijk}^2.
		\end{align*}
		This proves \eqref{eq:anti-ric-diagonal}.
		
		Finally, suppose that $\prs$ is Euclidean and that
		$[\h,\h]=\h\ne\{0\}$. Let $u$ be a nonzero eigenvector of $P$
		associated with its largest eigenvalue. Choose a $Q$-orthonormal
		eigenbasis $(e_1,\ldots,e_n)$ of $P$ with $e_i=u/\sqrt{Q(u,u)}$
		and $\lambda_i=\max_j\lambda_j$. Since all the eigenvalues of $P$
		are positive, we have
		\[
		|\lambda_j-\lambda_k|<\max(\lambda_j,\lambda_k)\leq\lambda_i.
		\]
		Thus all the coefficients in \eqref{eq:anti-ric-diagonal}
		are strictly positive. Moreover, since $[\h,\h]=\h$, there exist
		$j<k$ such that $\phi_{ijk}=Q(e_i,[e_j,e_k])\ne0$.
		Consequently, $\ric^0(e_i,e_i)>0$, and hence $\ric^0(u,u)>0$.
	\end{proof}

	Recall that the main purpose of this paper is to investigate whether
	every compact connected homogeneous Ricci-flat Lorentzian manifold is
	flat. By a theorem of G\"unther \cite{Gunther}, such a manifold is either
	flat or has a compact isometry group. Thus, in investigating the nonflat
	case, it suffices to consider homogeneous spaces $G/K$, where $G$ is a
	compact connected Lie group acting almost effectively and $K$ is a
	closed subgroup of $G$. Passing, if necessary, to the finite homogeneous
	covering $G/K^0\to G/K$, where $K^0$ denotes the identity component of $K$,
	we may assume that $K$ is connected.
	
	Let $\G$ and $\kalg$ denote the Lie algebras of $G$ and $K$, respectively.
	We shall now use Proposition~\ref{prop:ricci-anticommutative} to derive
	formulas for the Ricci tensor of $G$-invariant Lorentzian metrics on $G/K$.
	
	Fix an $\operatorname{Ad}(G)$-invariant positive definite inner product
	$Q$ on $\G$, and consider the $Q$-orthogonal reductive decomposition
	\begin{equation}\label{reduction}
		\G=\kalg\oplus_Q\m,\qquad
		\m=\kalg^{\perp_Q},\qquad [\kalg,\m]\subset\m.
	\end{equation}
	For any $X,Y\in\G$, we denote by $[X,Y]_{\kalg}$ and $[X,Y]_{\m}$
	the projections of $[X,Y]$ onto $\kalg$ and $\m$, respectively, with
	respect to \eqref{reduction}. The projected bracket makes $\m$ an
	anticommutative algebra, not necessarily a Lie algebra. The invariance
	of $Q$ yields
	\begin{equation}\label{eq:invariance}
		Q([X,Y]_{\m},Z)+Q(Y,[X,Z]_{\m})=0,
		\qquad X,Y,Z\in\m.
	\end{equation}
	Moreover, the Jacobi identity in $\G$ gives, for all $X,Y,Z\in\m$,
	\begin{equation}\label{jacobi}
		\sum_{\mathrm{cyc}(X,Y,Z)}[X,[Y,Z]_{\m}]_{\m}
		=\sum_{\mathrm{cyc}(X,Y,Z)}[[X,Y]_{\kalg},Z],
	\end{equation}
	where the sums are taken over cyclic permutations of $X,Y,Z$.
	By \eqref{eq:invariance}, we have the $Q$-orthogonal decomposition
	\[
	\m=Z(\m)\oplus_Q\D(\m),\qquad
	\D(\m)=[\m,\m]_{\m}=Z(\m)^{\perp_Q},
	\]
	where $Z(\m)$ is the center of the anticommutative algebra
	$(\m,[\cdot,\cdot]_{\m})$ and $[\m,\m]_{\m}$ denotes the linear span
	of its brackets.
	
	\begin{lemma}\label{lem:derived-dimension}
		If $\D(\m)\ne\{0\}$, then either $\dim\D(\m)=3$ or
		$\dim\D(\m)\geq5$.
	\end{lemma}
	\begin{proof}
		By \eqref{eq:invariance}, the trilinear form
		\[
		\varphi(X,Y,Z)=Q([X,Y]_{\m},Z),\qquad X,Y,Z\in\m,
		\]
		is alternating. Its kernel
		$\ker\varphi=\{X\in\m:\iota_X\varphi=0\}$ is precisely $Z(\m)$.
		Hence its restriction to $\D(\m)$ has trivial kernel.
		In particular, this restriction is nonzero, so $\dim\D(\m)\geq3$.
		If $\dim\D(\m)=4$, choose an orientation of $\D(\m)$ and let $*$
		denote the Hodge star associated with $Q|_{\D(\m)}$.
		Then $\varphi|_{\D(\m)}=*\alpha$ for some nonzero covector
		$\alpha\in\D(\m)^*$, and $\iota_{\alpha^{\sharp_Q}}(*\alpha)=0$,
		contradicting the triviality of its kernel.
	\end{proof}
	
	Since $K$ is connected, the fixed-point subspace of the isotropy
	representation is
	\begin{equation}\label{mk}
		\m^K=\{X\in\m:\operatorname{Ad}(k)X=X\ \text{for every }k\in K\}
		=\{X\in\m:[\kalg,X]=0\}.
	\end{equation}
	In particular, $Z(\G)\cap\m\subset\m^K$.
	For $X,Y\in\m^K$ and $Z\in\kalg$, the invariance of $Q$ gives
	$Q([X,Y],Z)=Q(X,[Y,Z])=0$, while the Jacobi identity shows that
	$[\kalg,[X,Y]]=0$. Hence $[X,Y]\in\m^K$. Thus $\m^K$ is a Lie
	subalgebra of $\G$, on which the restriction of $Q$ is an invariant
	Euclidean inner product. In particular, $\m^K$ is a Lie algebra of
	compact type.
	
	A $G$-invariant Lorentzian metric on $G/K$ is determined by an
	invertible, $Q$-self-adjoint, $\operatorname{Ad}(K)$-equivariant
	endomorphism $P$ of $\m$ with exactly one negative eigenvalue,
	counted with multiplicity, via
	\[
	\langle X,Y\rangle=Q(PX,Y),\qquad X,Y\in\m.
	\]
	Since $K$ is connected, it fixes the negative eigenline of $P$
	pointwise. Hence there exist $u\in\m^K$ and $a>0$ such that
	$Q(u,u)=1$ and $Pu=-au$. Since $P$ preserves both $\m^K$ and its
	$Q$-orthogonal complement, the restriction of the metric to $\m^K$
	is Lorentzian, while its restriction to $(\m^K)^{\perp_Q}$ in $\m$
	is positive definite.
	
	Let $o=eK$ and identify $T_o(G/K)$ with $\m$. The Levi-Civita
	connection is encoded by the Nomizu product $\Lu$, characterized by
	\begin{equation}\label{eq:compact-lorentz-Koszul}
		2\langle\Lu_XY,Z\rangle
		=\langle[X,Y]_{\m},Z\rangle
		+\langle[Z,X]_{\m},Y\rangle
		+\langle[Z,Y]_{\m},X\rangle.
	\end{equation}
	In particular, $\Lu_X^*=-\Lu_X$ and
	$\Lu_XY-\Lu_YX=[X,Y]_{\m}$. With the curvature convention
	$\mathrm{Rie}(X,Y)=[\nabla_X,\nabla_Y]-\nabla_{[X,Y]}$, the curvature
	and Ricci tensors at $o$ satisfy
	\begin{equation}\label{eq:compact-lorentz-curvature}
		\begin{aligned}
			\mathrm{Rie}(X,Y)
			&=[\Lu_X,\Lu_Y]-\Lu_{[X,Y]_{\m}}
			-\operatorname{ad}_{[X,Y]_{\kalg}}|_{\m},\\
			\operatorname{ric}(X,Y)
			&=\operatorname{tr}_{\m}\bigl(Z\mapsto\mathrm{Rie}(Z,X)Y\bigr).
		\end{aligned}
	\end{equation}
	For these standard formulas, see \cite[Chapter~X, Sections~2--3]{KobayashiNomizu}.
	The Ricci endomorphism is defined by
	$\langle\operatorname{Ric}X,Y\rangle=\operatorname{ric}(X,Y)$.
	
	By \eqref{eq:invariance}, the anticommutative algebra
	$(\m,[\cdot,\cdot]_{\m})$ satisfies the hypotheses of
	Proposition~\ref{prop:ricci-anticommutative}. Its Levi-Civita product
	with respect to $\langle\cdot,\cdot\rangle$ is precisely $\Lu$.
	Denote by $\ric^0$ the corresponding algebraic Ricci tensor. It follows
	from \eqref{eq:compact-lorentz-curvature} that
	\[
	\ric(X,Y)=\ric^0(X,Y)+\operatorname{tr}_{\m}
	\bigl(Z\mapsto [[X,Z]_{\kalg},Y]\bigr).
	\]
	Let $(e_i)_{i=1}^n$ and $(z_\alpha)_{\alpha=1}^q$ be
	$Q$-orthonormal bases of $\m$ and $\kalg$, respectively.
	By the invariance of $Q$, we have
	\begin{align*}
		\operatorname{tr}_{\m}\bigl(Z\mapsto [[X,Z]_{\kalg},Y]\bigr)
		&=\sum_i Q([[X,e_i]_{\kalg},Y],e_i)\\
		&=\sum_{i,\alpha}Q([X,e_i],z_\alpha)Q([Y,e_i],z_\alpha)\\
		&=\sum_{i,\alpha}Q([z_\alpha,X],e_i)Q([z_\alpha,Y],e_i)\\
		&=\sum_\alpha Q([z_\alpha,X],[z_\alpha,Y])=Q(CX,Y),
	\end{align*}
	where
	\begin{equation}\label{eq:isotropy-casimir}
		C=-\sum_{\alpha=1}^q
		\bigl(\operatorname{ad}_{z_\alpha}|_{\m}\bigr)^2.
	\end{equation}
	The operator $C$ is $Q$-self-adjoint and positive semidefinite.
	It commutes with $P$, since $P$ commutes with
	$\operatorname{ad}_{z_\alpha}|_{\m}$ for every $\alpha$.
	Moreover, since $K$ is connected, $\ker C=\m^K$. We conclude that
	\begin{equation}\label{ric}
		\operatorname{ric}(X,Y)=\ric^0(X,Y)+Q(CX,Y).
	\end{equation}
	With the notation of Proposition~\ref{prop:ricci-anticommutative}, namely
	$D_X=\operatorname{ad}^{\m}_X$, $\Ru_XY=\Lu_YX$ and
	$\ji_X=P^{-1}D_{PX}$, we have
	\begin{equation}\label{r0}
		\begin{aligned}
			\ric^0(X,Y)
			&=-\operatorname{tr}(\Ru_X\Ru_Y)\\
			&=-\frac12\operatorname{tr}(D_XD_Y)
			-\frac12\operatorname{tr}(D_X^*D_Y)
			-\frac14\operatorname{tr}(\ji_X\ji_Y).
		\end{aligned}
	\end{equation}
	
	In particular, combining \eqref{ric} with \eqref{eq:anti-ric-diagonal},
	for any $Q$-orthonormal eigenbasis $(e_1,\ldots,e_n)$ of $P$, with
	$Pe_i=\lambda_i e_i$ and $\phi_{ijk}=Q([e_i,e_j]_{\m},e_k)$, we obtain
	\begin{equation}\label{eq:compact-lorentz-diagonal}
		\operatorname{ric}(e_i,e_i)
		=Q(Ce_i,e_i)+\frac12\sum_{j<k}
		\frac{\lambda_i^2-(\lambda_j-\lambda_k)^2}{\lambda_j\lambda_k}
		\,\phi_{ijk}^2.
	\end{equation}
	
	Finally, evaluation at $o$ identifies the space of $G$-invariant
	vector fields on $G/K$ with $\m^K$. For $X\in\m^K$, the flow of the
	corresponding invariant vector field is given by
	$gK\mapsto g\exp(tX)K$. Since $[X,\kalg]=0$, the adjoint action of
	$\exp(tX)$ preserves $\m$, and this flow consists of isometries if and
	only if $D_X$ is skew-adjoint with respect to the metric. Thus, using
	$D_X^*=-P^{-1}D_XP$ and
	$2\Ru_X=-(D_X+D_X^*+\ji_X)$, we obtain
	\begin{equation}\label{eq:invariant-killing}
		\begin{aligned}
			\mathrm{Kill}^G
			&=\{X\in\m^K:D_X+D_X^*=0\}\\
			&=\{X\in\m^K:\Ru_X+\Ru_X^*=0\}\\
			&=\{X\in\m^K:[P,D_X]=0\}.
		\end{aligned}
	\end{equation}
	
	Throughout the paper, given a Euclidean vector space $(V,Q)$,
	we denote by $A^T$ the $Q$-adjoint of an endomorphism $A$ of $V$.
	The Hilbert--Schmidt inner product on $\operatorname{End}(V)$ and its
	associated norm are given by
	\[
	\langle A,B\rangle_{\mathrm{HS}}=\operatorname{tr}(A^TB),
	\qquad
	\|A\|_{\mathrm{HS}}^2=\operatorname{tr}(A^TA)
	=\sum_{i=1}^{\dim V}Q(Ae_i,Ae_i),
	\]
	where $(e_i)$ is any $Q$-orthonormal basis of $V$. In particular,
	if $A$ is $Q$-self-adjoint (respectively, $Q$-skew-adjoint), then
	\[
	\|A\|_{\mathrm{HS}}^2=\operatorname{tr}(A^2)
	\qquad
	\bigl(\text{respectively, }\|A\|_{\mathrm{HS}}^2
	=-\operatorname{tr}(A^2)\bigr).
	\]

		\section{Structural Properties and Flatness in Low Dimensions}
		\label{section3}
		
		In this section, we establish several structural properties
		of compact homogeneous Ricci-flat Lorentzian manifolds,
		without any restriction on their dimension. As an application
		of these properties, we prove Theorem~\ref{main} in dimensions
		at most five. These structural results will also play
		a crucial role in the study of dimensions six and seven
		in the subsequent sections.

	We begin with a flatness
	criterion in terms of invariant timelike Killing vector fields.
	
	\begin{lemma}\label{Le}
		Every Killing vector field on a compact connected flat Lorentzian
		manifold is parallel.
	\end{lemma}
	\begin{proof}
		Let $X$ be a Killing vector field and define $A\in\Gamma(\operatorname{End}(TM))$
		by $A(Y)=\nabla_YX$. The Killing equation implies that $A$ is
		skew-adjoint. Since the metric is flat, for any $Y,Z\in\X(M)$, 
		\[ \na_Y\na_ZX-\na_{\na_YZ}X=0. \]Thus $\na A=0$.
		Set $f=g(X,X)$. For all vector fields $Y,Z$, we have
		\[
		\begin{aligned}
			\operatorname{Hess} f(Y,Z)
			&=2g\bigl((\nabla_YA)Z,X\bigr)+2g(AZ,AY)\\
			&=2g(AY,AZ).
		\end{aligned}
		\]
		Thus $\operatorname{Hess}f$ is parallel. By compactness, $f$ attains a
		maximum and a minimum. At these points its Hessian is, respectively,
		negative and positive semidefinite. As a parallel symmetric bilinear
		form has the same signature at every point of a connected manifold,
		we obtain $\operatorname{Hess}f=0$. Hence
		\[
		g(AY,AZ)=0\qquad\text{for all }Y,Z,
		\]
		so $\operatorname{Im}A$ is totally isotropic. Since $g$ is Lorentzian,
		$\operatorname{rank}A\leq1$. On the other hand, the rank of a
		skew-adjoint endomorphism of a nondegenerate scalar product space is
		even, because it equals the rank of the associated alternating
		bilinear form. Therefore $A=0$, and $X$ is parallel.
	\end{proof}
	
	The following theorem collects several equivalent
	characterizations of flatness for compact homogeneous
	Ricci-flat Lorentzian manifolds. It is essentially a
	consequence of classical results of Wolf on flat
	homogeneous pseudo-Riemannian manifolds
	\cite{Wolf1962}, Marsden on geodesic completeness
	\cite{Marsden1973}, and Romero and S\'anchez on
	timelike Killing vector fields
	\cite{RomeroSanchez1996,RomeroSanchez1998}.
	We state these characterizations together and provide
	a proof for completeness, since they will play a
	central role in our subsequent study.
	
	\begin{theorem}\label{thm:flatness-criteria}
		Let $(M,g)$ be a compact connected homogeneous Ricci-flat Lorentzian
		manifold, and let $G$ be a connected Lie group acting transitively by
		isometries. The following assertions are equivalent:
		\begin{enumerate}
			\item $(M,g)$ is flat.
			\item $(M,g)$ admits a $G$-invariant timelike Killing vector field.
			\item $(M,g)$ admits a $G$-invariant timelike parallel vector field.
			\item The identity component $\operatorname{Isom}_0(M,g)$ is abelian.
		\end{enumerate}
	\end{theorem}
	
	\begin{proof}
		Assume that $(M,g)$ is flat. By Lemma~\ref{Le},
		every Killing vector field on $M$ is parallel.
		In particular, all Killing vector fields commute.
		Since $M$ is compact, every Killing vector field is
		complete. It follows that the Lie algebra of
		$\operatorname{Isom}(M,g)$ is abelian, and hence
		its identity component $\operatorname{Isom}_0(M,g)$
		is an abelian Lie group.
		This proves $(1)\Rightarrow(4)$.
		Moreover, since the $G$-action is transitive, the
		evaluation map at any point $p\in M$ from $\G$ to
		$T_pM$ is surjective. Hence there exists a fundamental
		Killing vector field which is timelike at $p$.
		By Lemma~\ref{Le}, this field is parallel and therefore
		timelike everywhere. Since it commutes
		with all fundamental vector fields and $G$ is
		connected, it is $G$-invariant.
		This proves $(1)\Rightarrow(3)$. 
		
		The implication $(3)\Rightarrow(2)$ is immediate. Suppose (2) holds
		and denote the invariant timelike Killing field by $T$ and $A=\na T$. 
		Since $T$ is a Killing vector field of constant length,
		we have
		$
		\nabla_TT=-\tfrac12\operatorname{grad}(g(T,T))=0.
		$
		Moreover, $A$ is skew-adjoint, vanishes on $T$, and
		preserves the Euclidean distribution $T^\perp$.
		Hence the classical Bochner identity
		(see \cite[Section~2, p.~143]{RomeroSanchez1998})
		yields
		\[
		\operatorname{ric}(T,T)
		=\operatorname{div}(\nabla_TT)-\operatorname{tr}(A^2)
		=-\operatorname{tr}\bigl((A|_{T^\perp})^2\bigr)
		=\|A|_{T^\perp}\|_{\mathrm{HS}}^2.
		\]
		Since $\ric=0$ and $T^\perp$ is Euclidean, we obtain
		$A=0$, so $T$ is parallel.
		After normalizing $g(T,T)=-1$, the Riemannian metric
		\[
		g_T=g+2g(T,\cdot)\otimes g(T,\cdot)
		\]
		is $G$-invariant and has the same Levi-Civita connection as $g$.
		It is consequently Ricci-flat and hence flat by the
		Alekseevskii--Kimel'fel'd theorem (or the compact Riemannian Bochner
		argument). Thus $(2)\Rightarrow(1)$.
		
		Finally, suppose that $\operatorname{Isom}_0(M,g)$ is abelian.
		Since $M$ is connected and homogeneous, this group acts transitively.
		Its fundamental Killing fields span every tangent space and commute.
		The scalar products between these fields are constant, by transitivity
		and commutativity of the action. The Koszul formula therefore implies
		that the fundamental fields are parallel. It follows that $g$ is flat,
		proving $(4)\Rightarrow(1)$.
	\end{proof}
	
	\begin{corollary}
		Suppose that $G$ is compact and connected and that the homogeneous
		Lorentzian metric on $G/K$ is Ricci-flat. If $G/K$ admits a nonzero
		$G$-invariant causal Killing vector field, then it is flat.
	\end{corollary}
	\begin{proof}
		By Theorem~\ref{thm:flatness-criteria}, it suffices to consider
		an invariant null Killing vector field, identified at the base
		point with a nonzero vector $u\in\m^K$. By
		\eqref{eq:invariant-killing}, $D_u^*=-D_u$ and $[P,D_u]=0$.
		Since $Cu=0$, equations \eqref{ric} and \eqref{r0} give
		\[
		0=\ric^0(u,u)=-\tfrac14\operatorname{tr}(\ji_u^2).
		\]
		Moreover, $\ji_u(Pu)=0$ and
		$\ji_u u=-P^{-1}D_u(Pu)=0$, since $D_u(Pu)=PD_u u=0$.
		The plane $\Pi=\operatorname{span}\{u,Pu\}$ is Lorentzian,
		because $\langle u,u\rangle=0$ and
		$\langle u,Pu\rangle=Q(Pu,Pu)>0$. Hence $\ji_u$ vanishes on
		$\Pi$ and preserves its Euclidean orthogonal complement.
		The preceding trace identity gives $\ji_u=0$, so $Pu\in Z(\m)$.
		Since $P$ is $K$-equivariant, $Pu\in\m^K$. Thus, by
		\eqref{eq:invariant-killing}, both $u$ and $Pu$ determine invariant
		Killing vector fields. Their span contains a timelike vector,
		and Theorem~\ref{thm:flatness-criteria} implies flatness.
	\end{proof}

	We now establish several structural properties of compact homogeneous Ricci-flat Lorentzian manifolds.
	In what follows, $G$ is a compact connected Lie group
	and $K$ is a connected closed subgroup of $G$ such that
	$G$ acts almost effectively on $G/K$. We assume that
	$G/K$ carries a $G$-invariant Lorentzian metric and
	retain the notation of the preceding section.
	
	Fix an $\operatorname{Ad}(G)$-invariant positive definite inner product
	$Q$ on $\G$, and consider the $Q$-orthogonal reductive decomposition
	\begin{equation*}
		\G=\kalg\oplus\m,\qquad
		\m=\kalg^{\perp_Q},\qquad [\kalg,\m]\subset\m.
	\end{equation*}
	The Lorentzian metric on $G/K$ is determined by an
	invertible, $Q$-self-adjoint, $\operatorname{Ad}(K)$-equivariant
	endomorphism $P$ of $\m$ with exactly one negative eigenvalue,
	counted with multiplicity, via
	\[
	\langle X,Y\rangle=Q(PX,Y),\qquad X,Y\in\m.
	\]
	For any subspace $V\subset\m$, we denote by $V^\perp$
	and $V^{\perp_Q}$ its orthogonal complements with
	respect to $\prs$ and $Q$, respectively.
	
	Let $Z(\m)$ denote the center of the anticommutative
	algebra $(\m,\br_\m)$ and put
	$\D(\m)=[\m,\m]_\m$. By the invariance of $Q$, we have
	\[
	\D(\m)=Z(\m)^{\perp_Q},
	\qquad
	\m=Z(\m)\oplus_Q\D(\m).
	\]
	This decomposition need not be orthogonal with
	respect to $\prs$. However, by the definition of $P$,
	we have
	\[
	P\bigl(\D(\m)^\perp\bigr)=Z(\m),
	\qquad
	P\bigl(Z(\m)^\perp\bigr)=\D(\m).
	\]
	\begin{proposition}\label{prop:center}
		If the homogeneous Lorentzian metric on $G/K$ is Ricci-flat, then
		\[
		Z(\mathfrak m)=Z(\mathfrak g)\cap\mathfrak m
		\qquad\text{and}\qquad
		\ric^0(Z(\mathfrak m),\mathfrak m)=0.
		\]
		In particular, $Z(\m)\subset\m^K$.
	\end{proposition}
	
	\begin{proof}
		Clearly, $Z(\G)\cap\m\subset Z(\m)$. We first identify the
		obstruction to the reverse inclusion, independently of the metric.
		Since $\operatorname{Ad}(K)$ acts by $Q$-orthogonal automorphisms of
		$(\m,\br_\m)$, both $Z(\m)$ and $\D(\m)$ are
		$\operatorname{Ad}(K)$-invariant. For $Z\in Z(\m)$,
		$X\in\D(\m)$ and $V\in\kalg$, we have
		$[Z,X]\in\kalg$ and
		\[
		Q([Z,X],V)=Q(Z,[X,V])=0,
		\]
		since $[X,V]\in\D(\m)=Z(\m)^{\perp_Q}$. Hence
		$[Z(\m),\D(\m)]=0$ in $\G$.
		
		Set
		\[
		\mathfrak k_1=[Z(\m),Z(\m)]\subset\kalg,
		\qquad
		\mathfrak z_1=[\mathfrak k_1,Z(\m)]\subset Z(\m).
		\]
		We claim that
		\[
		Z(\m)=Z(\G)\cap\m
		\quad\Longleftrightarrow\quad \mathfrak z_1=0.
		\]
		The forward implication is immediate. Conversely, if
		$\mathfrak z_1=0$, then, for $W\in\mathfrak k_1$ and
		$Z,Z'\in Z(\m)$, the invariance of $Q$ gives
		\[
		Q(W,[Z,Z'])=Q([W,Z],Z')=0.
		\]
		Thus $\mathfrak k_1$ is $Q$-orthogonal to itself and hence
		$\mathfrak k_1=0$. Together with $[Z(\m),\D(\m)]=0$, this gives
		$[Z(\m),\m]=0$. Consequently, for $V\in\kalg$ and
		$Z\in Z(\m)$, we have
		\[
		Q([V,Z],X)=Q(V,[Z,X])=0,\qquad X\in\m.
		\]
		Since $[V,Z]\in\m$, it follows that $[V,Z]=0$, proving the claim.
		
		We now use Ricci-flatness to show that $\mathfrak z_1=0$.
		By the Jacobi identity and $[Z(\m),\D(\m)]=0$, we have
		$[\mathfrak k_1,\D(\m)]=0$. Hence
		$\mathfrak z_1=[\mathfrak k_1,\m]$. Since $P$ commutes with the
		infinitesimal isotropy action, this identity implies that
		$\mathfrak z_1$ is $P$-invariant.
		
		For any $Z\in\mathfrak z_1$, both $Z$ and $PZ$ belong to
		$Z(\m)$. Thus $D_Z=\ji_Z=0$, and the identity
		$2\Ru_Z=-(D_Z+D_Z^*+\ji_Z)$ gives $\Ru_Z=0$.
		By \eqref{r0} and \eqref{ric}, Ricci-flatness yields
		\[
		0=\ric(Z,Z)=Q(CZ,Z).
		\]
		Since $C$ is positive semidefinite and $\ker C=\m^K$, we obtain
		$\mathfrak z_1\subset\m^K$. On the other hand,
		\[
		\mathfrak z_1\subset[\kalg,\m]
		=(\m^K)^{\perp_Q}.
		\]
		Therefore $\mathfrak z_1=0$, and the claim gives
		$Z(\m)=Z(\G)\cap\m\subset\m^K$.
		Finally, for $Z\in Z(\m)$, we have $CZ=0$ and, by \eqref{ric}
		and Ricci-flatness, $\ric^0(Z,X)=0$ for all $X\in\m$.
	\end{proof}
	
	\begin{remark}
		The proof of Proposition~\ref{prop:center} does not use the
		Lorentzian signature. Its conclusions remain valid for any
		$G$-invariant Ricci-flat pseudo-Riemannian metric on $G/K$,
		with $G$ compact and $K$ connected.
	\end{remark}

	\begin{proposition}\label{prop:centernon}
		If the homogeneous Lorentzian metric on $G/K$ is Ricci-flat and
		$\m$ is not abelian, then the restriction of $\prs$ to $Z(\m)$
		is positive definite. In particular, $Z(\m)$ is nondegenerate.
	\end{proposition}
	
	\begin{proof}
		By Proposition~\ref{prop:center}, $Z(\m)\subset\m^K$.
		Since $D_Z=0$ for every $Z\in Z(\m)$, it follows from
		\eqref{eq:invariant-killing} that every element of $Z(\m)$
		defines a $G$-invariant Killing vector field. If $Z(\m)$ contained
		a timelike vector, Theorem~\ref{thm:flatness-criteria} would imply
		that the metric is flat and that $\operatorname{Isom}_0(G/K,g)$
		is abelian. Since $G$ is connected and acts almost effectively,
		its Lie algebra would be abelian, contrary to the assumption on $\m$.
		
		Now suppose that $Z(\m)$ contains a nonzero null vector $Z$. Since
		\[
		\langle Z,PZ\rangle=Q(PZ,PZ)>0,
		\]
		the plane $\Pi=\operatorname{span}\{Z,PZ\}$ is Lorentzian.
		Moreover, the skew-adjoint endomorphism $\ji_Z=P^{-1}D_{PZ}$
		vanishes on $\Pi$, since $Z$ is central and $[PZ,PZ]_{\m}=0$.
		Hence it preserves the Euclidean space $\Pi^\perp$.
		By Proposition~\ref{prop:center} and \eqref{r0},
		\[
		0=\ric^0(Z,Z)
		=-\frac14\operatorname{tr}(\ji_Z^2)
		=\frac14\|\ji_Z|_{\Pi^\perp}\|_{\mathrm{HS}}^2.
		\]
		Thus $\ji_Z=0$, so $PZ\in Z(\m)$ and consequently
		$\Pi\subset Z(\m)$. This contradicts the fact that $Z(\m)$
		contains no timelike vector.
		
		Therefore every nonzero vector in $Z(\m)$ is spacelike,
		which completes the proof.
	\end{proof}

		\begin{proposition}\label{prop:dernon}
		If the homogeneous Lorentzian metric on $G/K$ is Ricci-flat and
		$(\mathfrak m,[\,,]_{\mathfrak m})$ is nonabelian, then
		$\mathcal D(\mathfrak m)$ is nondegenerate and Lorentzian.
	\end{proposition}
	
	\begin{proof} First note that,
		by Theorem~\ref{thm:flatness-criteria}, the existence of a
		$G$-invariant timelike Killing vector field would imply that the
		metric is flat and that $\operatorname{Isom}_0(G/K,g)$ is abelian.
		In that case, the fundamental vector fields of the connected group
		$G$ commute, and hence $[\mathfrak m,\mathfrak m]_{\mathfrak m}=0$,
		contrary to our assumption.
		
		Since $\m$ is Lorentzian, $\D(\m)$ is nondegenerate
		and Lorentzian if and only if the restriction of $\prs$ to $\D(\m)^\perp$ is  positive definite. Suppose, to the contrary, that it contains a
		nonzero vector $w$ with $\langle w,w\rangle\leq 0$. By the identity
		\[
		P(\mathcal D(\mathfrak m)^\perp)=Z(\mathfrak m),
		\]
		the vector $z=Pw$ is central. Proposition~\ref{prop:center} and the
		$K$-equivariance of $P$ imply that both $w$ and $z$ belong to
		$\mathfrak m^K$. In particular, $Cw=0$, and Ricci-flatness gives
		\begin{equation}\label{eq:ricci-mixed-null-center}
			\operatorname{ric}^0(w,X)=0
			\qquad\text{for all }X\in\mathfrak m.
		\end{equation}
		
		Put $D=D_w$ and
		$S=\tfrac12(D+D^*)$. Since $Pw=z$ is central, we have
		$ \ji_w=P^{-1}D_{Pw}=0$.
		Thus, by \eqref{r0} and \eqref{eq:ricci-mixed-null-center},
		\begin{equation}\label{eq:dernon-trace-identities}
			\operatorname{tr}(S^2)=0,
			\qquad
			\operatorname{tr}(SD_X)=0
			\quad(X\in\mathfrak m).
		\end{equation}
		Moreover, $Dw=Dz=0$ and
		$\operatorname{Im}D\subset\mathcal D(\mathfrak m)\subset w^\perp$,
		so $D^*w=0$ and $Sw=0$.
		
		\smallskip
		\noindent\emph{Case 1: $w$ is timelike.}
		Since $S$ is self-adjoint and annihilates $w$, it preserves the
		Euclidean space $w^\perp$. Therefore
		\[
		0=\operatorname{tr}(S^2)
		=\|S|_{w^\perp}\|_{\mathrm{HS}}^2.
		\]
		Hence $S=0$, and $w$ determines a $G$-invariant timelike Killing
		vector field, which is impossible by the first paragraph.
		
		\smallskip
		\noindent\emph{Case 2: $w$ is null.}
		Since
		\[
		\langle w,z\rangle=Q(Pw,z)=Q(z,z)>0,
		\]
		the plane $\operatorname{span}\{w,z\}$ is Lorentzian. Choose a null
		vector $v$ in this plane with $\langle w,v\rangle=1$ and let
		$E=\operatorname{span}\{w,v\}^\perp$. Then $E$ is Euclidean and
		$Dv=0$, since $Dw=Dz=0$. With respect to the decomposition
		$\mathfrak m=\mathbb Rw\oplus E\oplus\mathbb Rv$, we may write
		\[
		D=\begin{pmatrix}0&b^*&0\\0&F&0\\0&0&0\end{pmatrix},
		\qquad
		D^*=\begin{pmatrix}0&0&0\\0&F^*&b\\0&0&0\end{pmatrix},
		\]
		where $b=D^*v\in E$, $b^*(X)=\langle b,X\rangle$ for $X\in E$,
		and $F\in\operatorname{End}(E)$. The first identity in
		\eqref{eq:dernon-trace-identities} gives
		\[
		0=4\operatorname{tr}(S^2)
		=\operatorname{tr}((F+F^*)^2).
		\]
		Since $E$ is Euclidean, we obtain $F+F^*=0$. Consequently, writing
		$u^\flat=\langle u,\cdot\rangle$, we have
		\[
		2S=w\otimes b^\flat+b\otimes w^\flat.
		\]
		Using the second identity in \eqref{eq:dernon-trace-identities}
		and the trace formula for rank-one endomorphisms, we obtain
		\begin{align*}
			0&=2\operatorname{tr}(SD_X)
			=\langle b,[X,w]_{\mathfrak m}\rangle
			+\langle w,[X,b]_{\mathfrak m}\rangle
			=-\langle b,DX\rangle
			=-\langle D^*b,X\rangle,
		\end{align*}
		since $w\in\mathcal D(\mathfrak m)^\perp$. Thus $D^*b=0$, and,
		as $b=D^*v$, we have $(D^*)^2v=0$. The $Q$-skew-adjointness of $D$
		gives $D^*=-P^{-1}DP$, so $D^2Pv=0$. In particular,
		\[
		Q(DPv,DPv)=-Q(Pv,D^2Pv)=0.
		\]
		Hence $DPv=0$ and $b=D^*v=0$. We conclude that $S=0$, or equivalently
		$D^*=-D$.
		
		Both $w$ and $z$ now determine $G$-invariant Killing vector fields:
		$w$ because $D^*=-D$, and $z$ because it is central. Since their
		span is Lorentzian, a suitable linear combination determines a
		$G$-invariant timelike Killing vector field. This is again impossible
		by the first paragraph.
		
		We have proved that $\mathcal D(\mathfrak m)^\perp$ is positive
		definite. Its orthogonal complement $\mathcal D(\mathfrak m)$ is
		therefore nondegenerate and Lorentzian.
	\end{proof}

	\begin{proposition}\label{lem:low-three-dimensional-derived}
		If the $G$-invariant Lorentzian metric on $G/K$ is Ricci-flat, then
		$\dim\D(\m)\ne3$.
	\end{proposition}
	
	\begin{proof}
		Suppose that $\D(\m)$ has dimension three.  By Proposition~\ref{prop:centernon},
		$Z(\m)$ is Euclidean. Hence $W=Z(\m)^\perp$ is
		three-dimensional and Lorentzian.
		
		For any $X\in\m$, the skew-adjoint endomorphism
		$\ji_X=P^{-1}D_{PX}$ vanishes on $Z(\m)$ and therefore
		preserves $W$. Consider the linear map
		\[
		\Psi:\m\longrightarrow\mathfrak{so}(W,g|_W),
		\qquad X\longmapsto\ji_X|_W.
		\]
		Since $\m=Z(\m)\oplus W$ and $\ji_X$ vanishes on
		$Z(\m)$, we have
		\[
		\Psi(X)=0\iff\ji_X=0\iff PX\in Z(\m).
		\]
		Thus $\ker\Psi=P^{-1}Z(\m)$, and consequently
		\[
		\operatorname{rank}\Psi=\dim\m-\dim Z(\m)
		=\dim\D(\m)=3=\dim\mathfrak{so}(W,g|_W).
		\]
		Hence $\Psi$ is surjective. For every $Z\in Z(\m)$ and
		$X\in\m$, Proposition~\ref{prop:center} and \eqref{r0} give
		\[
		0=\ric^0(Z,X)=-\tfrac14\operatorname{tr}_W(\Psi(Z)\Psi(X)).
		\]
		The trace pairing on $\mathfrak{so}(W,g|_W)$ is nondegenerate:
		indeed, the self-adjoint and skew-adjoint endomorphisms are
		orthogonal complementary subspaces for the nondegenerate trace
		pairing on $\operatorname{End}(W)$. By surjectivity, $\Psi(Z)=0$,
		so $PZ\in Z(\m)$. It follows that $P$ preserves both
		$Z(\m)$ and $\D(\m)=Z(\m)^{\perp_Q}$. Thus these
		subspaces are also orthogonal with respect to $\prs$, and
		$\D(\m)$ is Lorentzian.
		
		Choose a $Q$-orthonormal eigenbasis $(e_1,e_2,e_3)$ of $P|_{\D(\m)}$
		with eigenvalues $-a,p,q$, where $a>0$ and $0<p\leq q$.
		Put $t=Q([e_1,e_2]_\m,e_3)$. Since the bracket three-form
		vanishes upon insertion of any central vector and is nonzero,
		$t\ne0$. Extending this basis by a $Q$-orthonormal eigenbasis
		of $P|_{Z(\m)}$, the diagonal Ricci formula
		\eqref{eq:anti-ric-diagonal} gives
		\[
		\ric^0(e_2,e_2)=\frac{t^2}{2aq}\bigl((q+a)^2-p^2\bigr)>0.
		\]
		This contradicts $\ric^0(e_2,e_2)=-Q(Ce_2,e_2)\leq0$ by
		\eqref{ric} and Ricci-flatness.
	\end{proof}
	
	Recall that the three-form $\phi\in\Lambda^3\D(\m)^*$ defined by
	\[
	\phi(X,Y,Z)=Q([X,Y]_{\m},Z),\qquad X,Y,Z\in\D(\m),
	\]
	has trivial contraction kernel and completely determines the projected
	bracket on $\D(\m)$. If $\phi$ admits a nonzero one-form $\alpha$ as an
	exterior factor, we may normalize $\alpha$ with respect to $Q$ and write
	$\phi=\alpha\wedge\omega$, where $v=\alpha^{\sharp_Q}$ and
	$\omega=\iota_v\phi$. Setting $H=\ker\alpha$, we obtain the
	$Q$-orthogonal decomposition $\D(\m)=\mathbb Rv\oplus H$ and
	\[
	[v,X]_{\m}=FX,\qquad
	[X,Y]_{\m}=Q(FX,Y)v,\qquad X,Y\in H,
	\]
	where $F$ is the $Q$-skew-adjoint endomorphism of $H$ defined by
	$Q(FX,Y)=\omega(X,Y)$. Since $\phi$ has trivial contraction kernel,
	$F$ is invertible. In particular, $\D(\m)$ is odd-dimensional.
	
	Three-forms admitting such a factor have been studied from an algebraic
	point of view in \cite{DerdzinskiPiccioneTerek2026} and, in dimension
	five, in connection with embedding problems in Calabi--Yau manifolds
	in \cite{DonaldsonLehmann2024}. They also occur as torsion forms in the
	study of naturally reductive homogeneous spaces; see, in particular,
	\cite[Sections~7 and~9.3]{AgricolaFerreiraFriedrich2015}. This latter
	connection is especially natural in our setting, since the torsion
	three-form of the canonical connection associated with the normal
	homogeneous Riemannian metric induced by $Q$ is the negative of the
	extension of $\phi$ to $\m$ by zero on $Z(\m)$. The following proposition shows that this
	structure is incompatible with Ricci-flatness in Lorentzian signature.

		\begin{proposition}[An obstruction to the existence
			of linear factors of the bracket three-form]
			\label{prop:rf-no-linear-factor-three-form}
			Suppose that the $G$-invariant Lorentzian metric on $G/K$ is Ricci-flat
			and that $\dim\D(\m)\geq5$.  Then the map
			\[
			\D(\m)^*\longrightarrow\Lambda^4\D(\m)^*,\qquad
			\lambda\longmapsto\lambda\wedge\phi
			\]
			is injective. Equivalently, $\phi$ has no nonzero one-form as an
			exterior factor.
		\end{proposition}
		
		\begin{proof}
			 Recall that
			$\m=Z(\m)\oplus_Q\D(\m)$ and that $\ker\phi=\{X\in\D(\m),\;\iota_X\phi=0\}=\{0\}$.
			
			\smallskip
			\noindent\emph{Step 1: Uniqueness of the factor line.}
			Suppose that $\alpha\wedge\phi=0$ for a $Q$-unit covector
			$\alpha\in\D(\m)^*$. Put $v=\alpha^{\sharp_Q}$,
			$H=\ker\alpha$ and $\omega=\iota_v\phi$. Contracting
			$\alpha\wedge\phi=0$ with $v$ gives
			\[
			\phi=\alpha\wedge\omega.
			\]
			Since $\iota_v\omega=0$ and $\ker\phi=\{0\}$, the restriction
			$\omega|_H$ is nondegenerate. Indeed, if $X\in H$ is in the kernel
			of this restriction, then $\iota_X\omega=0$ on $\D(\m)$ and hence
			$\iota_X\phi=0$.
			
			We claim that $\mathbb R\alpha$ is the unique factor line of $\phi$.
			Otherwise, let $\beta$ be a covector independent of $\alpha$ such that
			$\beta\wedge\phi=0$. Choose $X\in H$ with $\beta(X)=1$.
			Contracting the latter identity with $X$ yields
			\[
			\phi=\beta\wedge\iota_X\phi
			=\alpha\wedge\beta\wedge\iota_X\omega.
			\]
			Thus $N=\ker\al\cap\ker\be\cap\ker(\iota_X\omega)\subset\ker\phi$. Since $\dim\D(\m)\geq5$, $N\not=\{0\}$,  a contradiction.

			\smallskip
			\noindent\emph{Step 2: The fixed space and the sign of $g(v,v)$.}
			The isotropy action preserves $Q$ and $\phi$, hence also the unique
			factor line $\mathbb R\alpha$. By connectedness of $K$, it fixes the
			 vector $v$, so $v\in\m^K$.
			
			If $X\in\D(\m)^K$, then $[X,\mathfrak k]=0$. Consequently,
			$\operatorname{Ad}(\exp(tX))$ preserves $\m$, its projected bracket,
			$Q$ and $\phi$. It therefore fixes $v$, by the same uniqueness and
			connectedness argument. Differentiating at $t=0$ gives
			$[X,v]_{\m}=0$, and hence $\iota_X\omega=0$. Since
			$\ker\omega=\mathbb Rv$ on $\D(\m)$, we obtain
			$\D(\m)^K=\mathbb Rv$. Together with $Z(\m)\subset\m^K$, this gives
			\[
			\m^K=Z(\m)\oplus_Q\mathbb Rv,\qquad
			H=(\m^K)^{\perp_Q}\cap\m.
			\]
			The spaces $\m^K$ and $H$ are $P$-invariant because $P$ is
			$K$-equivariant and $Q$-self-adjoint. The unique negative eigenline of
			$P$ is fixed by the connected isotropy, so $g|_H$ is positive definite.
			As $\D(\m)=\mathbb Rv\oplus_Q H=\mathbb Rv\oplus^\perp H$ (the last
			orthogonality is with respect to $g$) and $\D(\m)$ is Lorentzian by
			Proposition~\ref{prop:dernon}, it follows that
			\[
			g(v,v)<0.
			\]
			
			\smallskip
			\noindent\emph{Step 3: Positivity of the Ricci trace on $H$.}
			Choose $Q$-orthonormal eigenbases $(e_i)$ of $H$ and $(u_s)$ of
			$\m^K$, with $Pe_i=p_i e_i$ and $Pu_s=q_s u_s$. Thus $p_i>0$ and
			$q_s\ne0$. Set
			\[
			a_s=Q(v,u_s),\qquad b_{ij}=\omega(e_i,e_j).
			\]
			Extend $\alpha$ and $\omega$ to $\m$ by zero on $Z(\m)$. Since the
			full bracket three-form vanishes upon insertion of a central vector,
			it is precisely $\alpha\wedge\omega$ on $\m$. In the chosen bases its
			only possibly nonzero coefficients, up to permutation, are
			\[
			Q([e_i,e_j]_{\m},u_s)=a_s b_{ij}.
			\]
			The diagonal Ricci formula (see Proposition \ref{prop:ricci-anticommutative}) gives directly
			\[
			\ric^0(e_i,e_i)=\frac12\sum_{j\ne i,s}
			\frac{p_i^2-(p_j-q_s)^2}{p_jq_s}\,b_{ij}^2a_s^2.
			\]
			Taking the $g$-trace over $H$ and grouping the terms indexed by
			$(i,j)$ and $(j,i)$, we use the elementary identity
			\[
			x^2-(y-z)^2+y^2-(x-z)^2=2z(x+y-z)
			\]
			to obtain
			\begin{align*}
				\operatorname{tr}_{g|_H}(\ric^0|_{H\times H})
				&=\sum_i\frac{\ric^0(e_i,e_i)}{p_i}\\
				&=\sum_{i<j}\frac{b_{ij}^2}{p_i p_j}
				\sum_s(p_i+p_j-q_s)a_s^2\\
				&=\sum_{i<j}\frac{p_i+p_j-g(v,v)}{p_i p_j}\,b_{ij}^2>0.
			\end{align*}
			Here the last equality follows from
			$\sum_s a_s^2=Q(v,v)=1$ and
			$\sum_s q_sa_s^2=Q(Pv,v)=g(v,v)$. Strict positivity follows from
			$p_i>0$, $g(v,v)<0$, and $\omega|_H\ne0$.
			On the other hand, Ricci-flatness and the nonnegativity of the isotropy
			term $C$ imply
			$\ric^0(e_i,e_i)=-Q(Ce_i,e_i)\leq0$ for every $i$.
			This contradicts the strict positivity of the trace and completes the
			proof.
		\end{proof}
		
	\begin{proposition}\label{cor:rf-derived-at-least-six}
		Suppose that the $G$-invariant Lorentzian metric
		on $G/K$ is Ricci-flat, then $\D(\m)=0$ or $\dim\D(\m)\geq6$.
	\end{proposition}
	\begin{proof}
		Dimensions one, two and four are excluded by
		Lemma~\ref{lem:derived-dimension}, while dimension
		three is excluded by Proposition \ref{lem:low-three-dimensional-derived}.
		
		If $\dim\D(\m)=5$, choose a volume form $\nu$ on $\D(\m)$. The
		alternating bilinear form $B$ on $\D(\m)^*$ defined by
		\[
		B(\lambda,\mu)\,\nu=\lambda\wedge\mu\wedge\phi
		\]
		has a nonzero radical because the dimension is odd. Any nonzero
		$\lambda$ in its radical satisfies $\lambda\wedge\phi=0$ by
		the perfect pairing between one-forms and four-forms. This
		contradicts Proposition~\ref{prop:rf-no-linear-factor-three-form}.
	\end{proof}

	\begin{theorem}\label{thm:low-dimensions-flat}
		Every compact connected homogeneous Ricci-flat Lorentzian manifold
		of dimension at most five is a torus with a translation-invariant
		Lorentzian metric. In particular, it is flat.
	\end{theorem}
	
	\begin{proof}
		Suppose first that $(M,g)$ is not flat. By G\"unther's theorem
		\cite[Corollary~3.1]{Gunther}, its isometry group is compact. Let
		$G=\operatorname{Isom}_0(M,g)$ and let $K$ be the stabilizer of a point.
		The group $G$ acts transitively, and, passing if necessary to
		$G/K^0$, we may apply the preceding proposition. Since
		$\dim\m=\dim M\leq5$, it follows that $\D(\m)=\{0\}$.
		By Proposition~\ref{prop:center}, $\m=Z(\m)\subset Z(\G)$.
		In particular, every element of $\m$ determines a $G$-invariant
		Killing vector field on $G/K^0$, by \eqref{eq:invariant-killing}.
		Choosing a timelike vector and applying
		Theorem~\ref{thm:flatness-criteria}, we find that the lifted metric
		is flat, and hence so is $g$, a contradiction.
		
		Thus $(M,g)$ is flat. By Theorem~\ref{thm:flatness-criteria},
		$\operatorname{Isom}_0(M,g)$ is abelian. Its action is transitive
		and effective, and is therefore free: every element of a stabilizer
		fixes every point by commutativity. The orbit map identifies $M$
		with this connected abelian Lie group. Since $M$ is compact, the
		group is a torus, and the metric is translation-invariant.
	\end{proof}
	
	\begin{corollary}
		Let $G$ be a connected semisimple Lie group acting transitively on a
		compact connected manifold $M$ of dimension $1\leq\dim M\leq5$.
		Then $M$ admits no $G$-invariant Ricci-flat Lorentzian metric.
	\end{corollary}
	\begin{proof}
		For such a metric, the preceding proof shows that
		$\operatorname{Isom}_0(M,g)$ is a torus. Every homomorphism from $G$
		to a torus is trivial, since $G$ is connected and $[\G,\G]=\G$.
		This contradicts transitivity in positive dimension.
	\end{proof}

	\section{The Six-Dimensional Case}\label{section4}
	
	The aim of this section is to complete the proof of
	Theorem~\ref{main} in dimension six. We first reduce
	the problem to the study of left-invariant Lorentzian
	metrics on $\mathrm{SU}(2)\times\mathrm{SU}(2)$.
	We then establish that this group admits no
	left-invariant Ricci-flat Lorentzian metric, thereby
	completing the proof of the conjecture in dimensions
	at most six.
	\subsection{Reduction to $SU(2)\times SU(2)$}
	
	\begin{theorem}\label{thm:dim6-reduction-su2sq}
		Let $(M,g)$ be a compact connected homogeneous Lorentzian manifold of
		dimension six. If $g$ is Ricci-flat and nonflat, then $(M,g)$ admits a
		finite homogeneous covering by $\mathrm{SU}(2)\times\mathrm{SU}(2)$
		endowed with a left-invariant Ricci-flat Lorentzian metric.
		In particular, to establish the compact homogeneous Ricci-flat
		Lorentzian conjecture in dimension six, it suffices to show that
		$\mathrm{SU}(2)\times\mathrm{SU}(2)$ admits no left-invariant
		Ricci-flat Lorentzian metric.
	\end{theorem}
	
	\begin{proof}
		Let $G=\operatorname{Isom}_0(M,g)$. By homogeneity and G\"unther's
		theorem~\cite[Corollary~3.1]{Gunther}, $G$ is transitive and compact.
		Write $M=G/K$ and adopt the notation of the preceding sections.
		Fix an $\operatorname{Ad}(G)$-invariant Euclidean inner product $Q$
		on $\G$ and consider the reductive decomposition
		\[
		\G=\kalg\oplus_Q\m,\qquad \m=\kalg^{\perp_Q}.
		\]
		If necessary, the structural results of the preceding sections may
		be applied on the finite homogeneous covering $G/K^\circ\to G/K$,
		without changing the reductive decomposition or the metric at the
		origin.
		
		\medskip
		\noindent\emph{Step 1: Reduction to a compact semisimple transitive group.}
		If $\D(\m)=0$, Proposition~\ref{prop:center} gives
		$\m=Z(\m)\subset Z(\G)$. Both the Levi-Civita product and the
		isotropy term in the curvature formula then vanish, so $g$ is flat.
		Since $g$ is nonflat and $\dim\m=6$,
		Proposition~\ref{cor:rf-derived-at-least-six} implies
		\[
		\D(\m)=\m,\qquad Z(\m)=0.
		\]
		Set $\mathfrak s=[\G,\G]$. By the invariance of $Q$,
		\[
		(\mathfrak s+\kalg)^{\perp_Q}
		=Z(\G)\cap\m\subset Z(\m)=0.
		\]
		Hence $\G=\mathfrak s+\kalg$. The connected derived subgroup
		$S=[G,G]$ is compact and semisimple, and its orbit through the
		origin is open, since
		\[
		\dim(S\cdot o)=\dim\mathfrak s-\dim(\mathfrak s\cap\kalg)
		=\dim\G-\dim\kalg=\dim M.
		\]
		This orbit is also closed by compactness of $S$. Thus $S$ is
		transitive, and $M\simeq S/L$, where $L=S\cap K$.
		
		Put $H=L^\circ$ and work on the finite homogeneous covering
		$S/H\to S/L$. Denote by $\mathfrak h$ the Lie algebra of $H$.
		From now on, use the semisimple reductive presentation
		\[
		\mathfrak s=\mathfrak h\oplus_Q\m,
		\qquad \m=\mathfrak h^{\perp_Q}\cap\mathfrak s,
		\]
		where $Q$ denotes the restriction of the original invariant inner
		product to $\mathfrak s$ and $\m$ now denotes the reductive complement
		in this presentation. The lifted metric is represented by the
		invertible, $Q$-self-adjoint, $\operatorname{Ad}(H)$-equivariant
		endomorphism $P$ of $\m$ defined by
		\[
		\langle X,Y\rangle=Q(PX,Y),\qquad X,Y\in\m.
		\]
		It has exactly one negative eigenvalue, counted with multiplicity.
		All the curvature formulas and structural results established above
		apply to this presentation.
		
		\medskip
		\noindent\emph{Step 2: The isotropy representation is multiplicity-free.}
		We claim that $\mathfrak h=0$. Suppose otherwise and set
		\[
		\mathfrak f=\m^H,\qquad V=\mathfrak f^{\perp_Q}\cap\m.
		\]
		As established in the preceding sections, $\mathfrak f$ is a Lie
		subalgebra of $\mathfrak s$. Moreover, $[\mathfrak f,\mathfrak h]=0$
		and the invariance of $Q$ gives $[\mathfrak f,V]\subset V$.
		Both $\mathfrak f$ and $V$ are $P$-invariant. Since $H$ is connected,
		it fixes the negative eigenline of $P$ pointwise. Thus
		$\mathfrak f$ is Lorentzian, $V$ is Euclidean, and $\dim V\leq 5$.
		
		If $V=\{0\}$, then $\m=\m^H$, and hence
		$[\h,\m]=0$. Consequently, $\h$ is an ideal of
		$\s$. Since the action of $S$ is almost effective,
		we obtain $\h=\{0\}$, which is precisely what we
		want to prove.

		We may therefore assume that $V\ne\{0\}$. Since the
		action of $S$ on $S/H$ is almost effective and $\h$
		acts trivially on $\mathfrak f$, the infinitesimal
		isotropy representation on $V$ is faithful.
		Choose a $Q$-orthogonal decomposition of $V$ into
		irreducible real $H$-modules. Since $H$ is connected
		and $V^H=\{0\}$, each summand has dimension at least two.
		
		The action of $S$ on $S/H$ is almost effective, since any element
		acting trivially on $S/H$ acts trivially on $S/L=M$ and the original
		$G$-action is effective. Hence the infinitesimal isotropy representation
		on $\m$, and therefore on $V$, is faithful. In particular, $V\neq0$.
		Choose a $Q$-orthogonal decomposition of $V$ into irreducible real
		$H$-modules. Since $H$ is connected and $V^H=0$, each summand has
		dimension at least two.
		
		If two summands were equivalent, the bound $\dim V\leq5$ would imply
		that $V=V_1\oplus V_2$, where $V_1$ and $V_2$ are equivalent
		irreducible modules of dimension two. Their infinitesimal
		representations have the same kernel. Faithfulness on $V$ would
		therefore imply faithfulness on $V_1$, giving an embedding
		$\mathfrak h\hookrightarrow\mathfrak{so}(V_1,Q)\simeq
		\mathfrak{so}(2)$. Since $\mathfrak h\neq0$, we would have
		$\dim\mathfrak h=1$ and hence $\dim\mathfrak s=7$, which is impossible
		for a compact semisimple Lie algebra. Indeed, the only compact simple
		Lie algebra of dimension less than eight is $\mathfrak{su}(2)$.
		Thus the irreducible summands of $V$ are pairwise inequivalent.
		In particular, every $H$-equivariant endomorphism of $V$ preserves each
		of these summands, and the restriction of $P$ to each summand is scalar
		by $Q$-self-adjointness and irreducibility.
		
		\medskip
		\noindent\emph{Step 3: The fixed-point subalgebra is nonabelian.}
		Suppose that $\mathfrak f$ is abelian, and choose a timelike eigenvector
		$u\in\mathfrak f$ of $P$. The operator $D_u$ vanishes on $\mathfrak f$
		and preserves $V$. Since $u$ is fixed by $H$, $D_u$ commutes with
		the $H$-action. By Step 2, $D_u$ preserves each irreducible summand of
		$V$, on which $P$ acts as a scalar. Consequently, $[P,D_u]=0$.
		By \eqref{eq:invariant-killing}, $u$ determines an $S$-invariant
		timelike Killing vector field. Theorem~\ref{thm:flatness-criteria}
		then implies that the lifted metric, and hence $g$, is flat, a
		contradiction.
		
		Thus $\mathfrak f$ is nonabelian. Since a Lie algebra of compact type
		of dimension at most two is abelian, $\dim\mathfrak f\geq3$. As
		$V\neq0$ and $V^H=0$, it follows that $\dim V\in\{2,3\}$.
		
		\medskip
		\noindent\emph{Step 4: Exclusion of the remaining isotropy dimensions.}
		
		\smallskip
		\noindent\emph{Case 1: $\dim V=2$.}
		Faithfulness gives an embedding
		$\mathfrak h\hookrightarrow\mathfrak{so}(V,Q)\simeq\mathfrak{so}(2)$.
		Thus $\dim\mathfrak h=1$ and $\dim\mathfrak s=7$, which is impossible
		as above.
		
		\smallskip
		\noindent\emph{Case 2: $\dim V=3$.}
		Since $V^H=0$ and every nontrivial irreducible real $H$-module has
		dimension at least two, $V$ is irreducible. Hence
		$P|_V=\lambda\operatorname{Id}_V$ for some $\lambda>0$.
		For every $X\in\mathfrak f$, the endomorphism $D_X|_V$ is
		$Q$-skew-adjoint and $H$-equivariant. Being skew-adjoint on an
		odd-dimensional Euclidean space, it has a nonzero kernel. This kernel
		is $H$-invariant, so irreducibility forces $D_X|_V=0$.
		Consequently,
		\[
		[\mathfrak f,V]=0.
		\]
		The invariance of $Q$ then gives $[V,V]_{\m}\subset V$.
		In particular, for every $Y\in V$, $D_Y$ vanishes on $\mathfrak f$
		and preserves $V$. Since $P|_V=\lambda\operatorname{Id}_V$, we have
		\[
		D_Y^*=-D_Y,\qquad \mathcal J_Y=P^{-1}D_{PY}=D_Y.
		\]
		It follows from \eqref{r0} that
		\[
		\ric^0(Y,Y)=-\tfrac14\operatorname{tr}(D_Y^2)
		=\tfrac14\|D_Y|_V\|_{\mathrm{HS}}^2\geq0.
		\]
		On the other hand, $C$ is positive semidefinite with respect to $Q$
		and $\ker C=\mathfrak f$. Thus, by \eqref{ric}, for every nonzero
		$Y\in V$,
		\[
		\ric(Y,Y)=\ric^0(Y,Y)+Q(CY,Y)>0,
		\]
		contradicting Ricci-flatness.
		
		\medskip
		\noindent\emph{Step 5: Conclusion.}
		The preceding arguments show that $\mathfrak h=0$. Since $H$ is
		connected, $H=\{e\}$, and hence $L$ is finite. As $S$ acts
		transitively on $M$, we obtain $\dim S=\dim M=6$. The only compact
		semisimple Lie algebra of dimension six is
		\[
		\mathfrak s\simeq\mathfrak{su}(2)\oplus\mathfrak{su}(2).
		\]
		Consequently, the universal covering group of $S$ is
		$\mathrm{SU}(2)\times\mathrm{SU}(2)$. The pullback of $g$ by the finite
		homogeneous covering
		\[
		\mathrm{SU}(2)\times\mathrm{SU}(2)\longrightarrow S
		\longrightarrow S/L\simeq M
		\]
		is a left-invariant Ricci-flat Lorentzian metric, as required.
	\end{proof}

		\subsection{Nonexistence of left-invariant Ricci-flat Lorentzian metrics on
		$\mathrm{SU}(2)\times\mathrm{SU}(2)$}
	\label{subsection:su2sq-nonexistence}
	
	The following theorem supplies the algebraic ingredient needed to prove Theorem \ref{main} in
	dimension six. 
	
	\begin{theorem}\label{thm:su2sq-no-rf-full}
		The Lie group $\mathrm{SU}(2)\times\mathrm{SU}(2)$ admits no
		left-invariant Ricci-flat Lorentzian metric.
	\end{theorem}
	
	Throughout this section, we write
	$\G=\mathfrak a\oplus\mathfrak b$, where
	$\mathfrak a\simeq\mathfrak b\simeq\mathfrak{su}(2)$
	are the two simple ideals, and let $g$ be a Lorentzian
	inner product on $\G$.
	
	The proof is organized into four steps.
	First, we express the scalar curvature $s(G,L,M)$
	in terms of the Gram matrix $G$ of the metric and
	two positive definite symmetric matrices $L$ and $M$
	encoding the Lie brackets on $\mathfrak a$ and
	$\mathfrak b$, respectively. We then show that
	Ricci-flatness implies the stationarity equations
	\[
	d_Ls(G,L,M)=d_Ms(G,L,M)=0.
	\]
	Second, under a suitable nondegeneracy assumption on
	the mixed pairing between $\mathfrak a$ and $\mathfrak b$,
	we establish a linear algebra reduction yielding
	an orthogonal decomposition
	\[
	\G=\Pi_1\oplus\Pi_2\oplus\Pi_3
	\]
	into two-dimensional subspaces.
	Third, we show that Ricci-flatness forces the mixed
	pairing $g|_{\mathfrak a\times\mathfrak b}$ to be
	nondegenerate, thereby justifying the use of this
	reduction. Finally, in the resulting adapted bases,
	we show that the stationarity equations alone lead
	to a contradiction, without having to invoke any
	additional Ricci-flatness equations.
	
	A remarkable feature of the proof is that the
	contradiction is obtained solely from the stationarity
	equations with respect to the bracket matrices $L$
	and $M$, without using the stationarity equations
	with respect to the metric matrix $G$.
	
	\paragraph{Step 1. Bracket matrices, scalar curvature and stationarity.}
	The scalar curvature of a left-invariant metric on a unimodular Lie group
	can be expressed in terms of its Killing form and Lie bracket (see,
	for instance, \cite{Besse, CoquereauxSU3}). For our purposes, we
	use a cofactor formulation that retains the coupling between the two
	ideals and remains valid in indefinite signature. We begin by explaining
	why the bracket matrices can be treated as independent positive definite
	symmetric matrices.
	
	Let $B_{\mathfrak{su}(2)}$ denote the Killing form of $\mathfrak{su}(2)$ and put $Q=-B_{\mathfrak{su}(2)}$.
	We orient \(\mathfrak{su}(2)\) by its Cartan form
	\[
	\omega(x,y,z)=Q([x,y],z).
	\]
	Throughout, a basis \(e=(e_1,e_2,e_3)\) of any copy of
	\(\mathfrak{su}(2)\) is called \emph{oriented} if
	\(\omega(e_1,e_2,e_3)>0\).
	
	\begin{lemma}[Bracket matrices of $\mathfrak{su}(2)$]\label{lem:su2-bracket-killing-form}
		For each oriented basis \(e=(e_1,e_2,e_3)\) of \(\mathfrak{su}(2)\), let \(L_e\) be the
		endomorphism of \(\mathfrak{su}(2)\) defined by
		\[
		L_ee_1=[e_2,e_3],\qquad L_ee_2=[e_3,e_1],\qquad L_ee_3=[e_1,e_2]
		\] and let $G=(Q(e_i,e_j))$ be the $Q$-Gram matrix of $e$.
		
		Then \(L_e\) is self-adjoint and positive definite with respect to \(Q\) and the matrix of $L_e$ in the basis $(e)$ is given by
		\begin{equation}\label{eq:su2-oriented-bracket-gram}
			[L_e]_e=\omega(e_1,e_2,e_3)\,G^{-1}
			=\sqrt{\frac{\det G}{2}}\,G^{-1}.
		\end{equation}
		Conversely, for every \(M\in\operatorname{Sym}_3^+(\mathbb R)\),
		there exists an oriented basis \(e\) of \(\mathfrak{su}(2)\) such that \([L_e]_e=M\).
	\end{lemma}
	
	\begin{proof}
		Put \(c=\omega(e_1,e_2,e_3)>0\). Since \(\omega\) is alternating,
		\(Q(L_ee_i,e_j)=c\,\delta_{ij}\). Thus the bilinear form
		\((x,y)\mapsto Q(L_ex,y)\) has matrix \(cI_3\) in \(e\), which proves
		self-adjointness and positivity and gives \(G[L_e]_e=cI_3\).
		
		To compute \(c\), take an oriented \(Q\)-orthonormal basis
		\(u=(u_1,u_2,u_3)\) and put \(t=\omega(u_1,u_2,u_3)\). Then $c=\sqrt{\det G}t$.
		By the definition of the Cartan form, $Q([u_i,u_j],u_k)=t$ for cyclic $(i,j,k)$, and the other two components of $[u_i,u_j]$ vanish. Hence $[u_i,u_j]=t u_k$ for cyclic $(i,j,k)$, so
		\(1=Q(u_1,u_1)=-\operatorname{tr}(\operatorname{ad}_{u_1}^2)=2t^2\).
		Hence $t=\frac1{\sqrt{2}}$, giving \(c=\sqrt{\det G/2}\).
		
		Conversely, given \(M\in\operatorname{Sym}_3^+(\mathbb R)\), let
		\(G=2(\det M)M^{-1}\). Denote \(G^{1/2}=(a_{ij})\) and put $e_i=a_{1i}u_1+a_{2i}u_2+a_{3i}u_3$. We get
		an oriented basis \(e\) with \(Q\)-Gram matrix \(G\).
		Since \(\det G=8(\det M)^2\),
		\eqref{eq:su2-oriented-bracket-gram} gives \([L_e]_e=M\).
	\end{proof}
	
	\begin{remark}\label{rem:su2-smooth-bracket-basis}
		Fix a positively oriented $Q$-orthonormal basis
		$u=(u_1,u_2,u_3)$ of $\mathfrak{su}(2)$. For every
		$M\in\operatorname{Sym}_3^+(\mathbb R)$, set
		\[
		A(M)=\bigl(2(\det M)M^{-1}\bigr)^{1/2},
		\qquad
		e_i(M)=\sum_{j=1}^3 A(M)_{ji}u_j,
		\quad i=1,2,3,
		\]
		where the square root is the unique positive definite symmetric
		square root. By the preceding lemma, $e(M)=(e_1(M),e_2(M),e_3(M))$
		is a positively oriented basis satisfying $[L_{e(M)}]_{e(M)}=M$.
		Thus, once $u$ is fixed, the assignment $M\mapsto e(M)$ is well-defined.
		Moreover, it is smooth: the maps $M\mapsto\det M$ and
		$M\mapsto M^{-1}$ are smooth, as is the positive definite square-root
		map on $\operatorname{Sym}_3^+(\mathbb R)$. Indeed, the latter is the
		inverse of the bijective squaring map $S\mapsto S^2$, whose differential
		at $S$ is $H\mapsto SH+HS$. In an orthonormal eigenbasis of $S$ with
		positive eigenvalues $s_i$, this differential multiplies the $(i,j)$-entry
		of $H$ by $s_i+s_j>0$, and hence is invertible.
		
		Furthermore, given any positively oriented basis $e^0$ with
		$[L_{e^0}]_{e^0}=M_0$, the reference basis $u$ may be chosen so that
		$e(M_0)=e^0$. Indeed, writing $e^0$ and $u$ as row vectors of basis
		elements, it suffices to take $u=e^0A(M_0)^{-1}$, which is positively
		oriented and $Q$-orthonormal since the $Q$-Gram matrix of $e^0$ is
		$A(M_0)^2$.
		
		Applying this construction separately to the two simple ideals
		$\mathfrak a$ and $\mathfrak b$, we obtain a smooth assignment
		\[
		\operatorname{Sym}_3^+(\mathbb R)\times
		\operatorname{Sym}_3^+(\mathbb R)
		\longrightarrow \mathcal B^+(\mathfrak a)\times
		\mathcal B^+(\mathfrak b),
		\qquad (L,M)\longmapsto(e(L),f(M)),
		\]
		where $\mathcal B^+$ denotes the space of positively oriented bases.
		In particular, any smooth variation of the bracket matrices $L$ and $M$
		can be realized by a smooth variation of the corresponding oriented
		bases, starting at any prescribed pair of bases realizing the initial
		bracket matrices.
	\end{remark}

	For a \(3\times3\) matrix \(N\), let \(C(N)\) denote its cofactor matrix 
	with \(C(N)_{ij}=(-1)^{i+j}\det N_{\widehat i\widehat j}\).
	Thus 
	$
	N^TC(N)=C(N)N^T=(\det N)I_3.
	$.

	\begin{lemma}[Scalar curvature in bases adapted to the simple ideals]
		\label{lem:su2sq-scalar-variation}
		Choose oriented bases \(e\) and \(f\)
		of the respective ideals, and put \(L=[L_e]_e\) and \(M=[L_f]_f\)
		as in Lemma~\ref{lem:su2-bracket-killing-form}.
		In the  basis \((e,f)\), write the Gram matrix of \(g\)
		and its inverse as
		\[
		G=\begin{pmatrix}A&B\\ B^{\mathsf T}&D\end{pmatrix},
		\qquad
		G^{-1}=\begin{pmatrix}U&V\\ V^{\mathsf T}&W\end{pmatrix}.
		\]
			Then the scalar curvature of the corresponding left-invariant metric is
		\begin{equation}\label{eq:su2full-scalar}
			\begin{aligned}
				s_g={}&\operatorname{tr}\bigl(UC(L)+WC(M)\bigr)\\
				&-\tfrac12\operatorname{tr}\bigl(ALC(U)L+DMC(W)M\bigr)
				-\operatorname{tr}\bigl(B^{\mathsf T}LC(V)M\bigr).
			\end{aligned}
		\end{equation}
	\end{lemma}
	
	\begin{proof} Since \(\mathfrak g\) is unimodular, the scalar-curvature formula
		of \cite[Eq.~(7)]{CoquereauxSU3} becomes
		\begin{equation}\label{eq:su2-unimodular-scalar}
			s_g=-\tfrac12\operatorname{tr}_g B_{\mathfrak g}
			-\tfrac12\langle\mu,\mu\rangle_g,
		\end{equation} where \(\mu\in\Lambda^2\mathfrak g^*\otimes\mathfrak g\) is the Lie
		bracket.
		We compute separately the Killing-form term and the bracket-norm term. 
		
		Let \(B_{\mathfrak g}(X,Y)=\operatorname{tr}(\operatorname{ad}_X
		\operatorname{ad}_Y)\) be the Killing form, and let \(K\) be the
		endomorphism determined by \(B_{\mathfrak g}(X,Y)=g(KX,Y)\).
		Since \([K]_{(e,f)}=G^{-1}[B_{\mathfrak g}]_{(e,f)}\), we have
		\[
		\operatorname{tr}_g B_{\mathfrak g}=\operatorname{tr}K
		=\operatorname{tr}\bigl(G^{-1}[B_{\mathfrak g}]_{(e,f)}\bigr).
		\]
		The dual metric \(g^{-1}\) induces a pairing on
		\(\Lambda^2\mathfrak g^*\) given, for \(\alpha,\beta,\gamma,\delta\in
		\mathfrak g^*\), by
		\[
		\langle\alpha\wedge\beta,\gamma\wedge\delta\rangle_g
		=\begin{vmatrix}
			g^{-1}(\alpha,\gamma)&g^{-1}(\alpha,\delta)\\
			g^{-1}(\beta,\gamma)&g^{-1}(\beta,\delta)
		\end{vmatrix}.
		\]
		On \(\Lambda^2\mathfrak g^*\otimes\mathfrak g\) we use the tensor product
		pairing
		\[
		\langle\eta\otimes X,\nu\otimes Y\rangle_g
		=\langle\eta,\nu\rangle_g\,g(X,Y).
		\]
		 	Let \(K_1\) and \(K_2\) be the Gram matrices of the negative Killing
		forms of \(\mathfrak a\) and \(\mathfrak b\) in \(e\) and \(f\),
		respectively. Since the two ideals commute,
		\[
		[B_{\mathfrak g}]_{(e,f)}=
		-\begin{pmatrix}K_1&0\\0&K_2\end{pmatrix}.
		\]
		By the converse formula for the Gram matrix in Lemma~\ref{lem:su2-bracket-killing-form},
		\(C(L)=(\det L)L^{-1}=K_1/2\) and
		\(C(M)=(\det M)M^{-1}=K_2/2\). Hence
		\[
		-\tfrac12\operatorname{tr}_g B_{\mathfrak g}
		=\operatorname{tr}\bigl(UC(L)+WC(M)\bigr).
		\]
		
		Let \((e^1,e^2,e^3,f^1,f^2,f^3)\) be the basis dual to \((e,f)\).
		For cyclic \((i,j,k)\), put \(\eta_i=e^j\wedge e^k\) and
		\(\theta_i=f^j\wedge f^k\). Since the mixed brackets vanish,
		\[
		\mu=\sum_{i=1}^3
		\bigl(\eta_i\otimes L_e e_i+\theta_i\otimes L_f f_i\bigr).
		\]
		Write this as \(\mu=\sum_{r=1}^6\xi_r\otimes X_r\), where
		\[
		\begin{aligned}
			(\xi_1,\ldots,\xi_6)&=(\eta_1,\eta_2,\eta_3,\theta_1,\theta_2,\theta_3),\\
			(X_1,\ldots,X_6)&=(L_e e_1,L_e e_2,L_e e_3,L_f f_1,L_f f_2,L_f f_3).
		\end{aligned}
		\]
		The matrix of \(g^{-1}\) in the dual basis is \(G^{-1}\).
		For example, $\langle\eta_1,\theta_2\rangle_g$
		is the minor with rows $(2,3)$ and columns $(3,1)$ of $V$,
		which is $C(V)_{12}$ with the indicated cyclic order.
		The same argument for each pair of basis two-forms gives the Gram
		matrix of the $\xi_r$:
		\[
		H=\begin{pmatrix}C(U)&C(V)\\ C(V)^{\mathsf T}&C(W)\end{pmatrix}.
		\]
		The columns of \(P=\operatorname{diag}(L,M)\) are the coordinates
		of the \(X_r\) in \((e,f)\), so their Gram matrix is \(S=P^{\mathsf T}GP\).
		By the tensor product pairing and the symmetry of \(S\),
		\[
		\langle\mu,\mu\rangle_g
		=\sum_{r,s=1}^6\langle\xi_r,\xi_s\rangle_g\,g(X_r,X_s)
		=\sum_{r,s=1}^6 H_{rs}S_{sr}
		=\operatorname{tr}(HS).
		\]
		Since \(L\) and \(M\) are symmetric, block multiplication gives
		\[
		\operatorname{tr}(HS)
		=\operatorname{tr}\bigl(ALC(U)L+DMC(W)M\bigr)
		+2\operatorname{tr}\bigl(B^{\mathsf T}LC(V)M\bigr),
		\]
		since the two mixed terms have the same trace by transposition and cyclicity.
		Substitution into \eqref{eq:su2-unimodular-scalar} yields
		\eqref{eq:su2full-scalar}.
	\end{proof}
	
	\smallskip
	\noindent\emph{From the scalar-curvature formula to stationarity.}
	The scalar-curvature expression may thus be viewed as a smooth function
	$s(G,L,M)$ on the product of the open set of Lorentzian Gram matrices
	and two positive definite cones. Varying $L,M$ with $G$ fixed means
	varying the metric on the fixed Lie algebra by transporting $G$ along
	a family of bases. The next lemma makes this observation precise.
	
	\begin{lemma}[First variation and stationarity of the bracket matrices]
		\label{lem:su2sq-bracket-stationarity}
		Suppose that $g$ is Ricci-flat.
		In oriented bases of the two ideals, let $G$ be the
		Gram matrix of $g$ and let
		$L,M\in\operatorname{Sym}_3^+(\mathbb R)$ be the
		corresponding bracket matrices. Then the
		scalar-curvature function $s$ defined in
		\eqref{eq:su2full-scalar} is stationary with respect
		to both bracket matrices, that is,
		\[
		d_Ls(G,L,M)=d_Ms(G,L,M)=0.
		\]
		Equivalently, regarding $s$ as a function of the
		independent entries of the symmetric matrices
		$L$ and $M$, we have
		\begin{equation}\label{eq:su2sq-all-first-variations}
			\frac{\partial s}{\partial L_{ij}}
			=\frac{\partial s}{\partial M_{ij}}=0,
			\qquad 1\leq i\leq j\leq3.
		\end{equation}
	\end{lemma}
	
	\begin{proof}
		\emph{Metric variations with fixed bases.}
		Let \(g_t\) be any smooth family of left-invariant Lorentzian metrics
		with \(g_0=g\), and put \(h=\dot g_0\). The pointwise first-variation
		formula \cite[Theorem~1.174(e)]{Besse} gives
		\begin{equation}\label{eq:su2sq-pointwise-first-variation}
			\left.\frac{d}{dt}\right|_{0}s_{g_t}
			=-\langle\operatorname{ric}_g,h\rangle_g
			+\delta_g\delta_g h+\Delta_g(\operatorname{tr}_g h),
		\end{equation}
		where \(\delta_g=-\operatorname{tr}_g\nabla\) on covariant tensors
		and \(\Delta_g=\delta_g d\) on functions.
		The trace \(\operatorname{tr}_g h\) is constant, and
		\(Z=(\delta_g h)^\sharp\) is left-invariant. For any left-invariant
		vector field \(Z\), the torsion-free and metric properties of \(\nabla\)
		give
		\[
		\operatorname{div}_g Z
		=\operatorname{tr}\bigl(Y\mapsto\nabla_Y Z\bigr)
		=\operatorname{tr}\bigl(\nabla_Z-\operatorname{ad}_Z\bigr)
		=-\operatorname{tr}(\operatorname{ad}_Z).
		\]
		Here \(\nabla_Z\) acts on left-invariant fields and is \(g\)-skew-adjoint.
		Since \(\mathfrak g\) is unimodular, \(\delta_g\delta_g h
		=-\operatorname{div}_g Z=0\). Ricci-flatness at \(t=0\) therefore gives
		\begin{equation}\label{eq:su2sq-matrix-first-variation}
			\left.\frac{d}{dt}\right|_{0}s_{g_t}
			=-\langle\operatorname{Ric}_g,h\rangle_g=0.
				\end{equation}
		Keeping the basis fixed and taking \(G(t)=G+tH\) for any symmetric
		matrix \(H\) yields \(d_Gs(G,L,M)[H]=0\), since \(G(t)\) is Lorentzian
		for all sufficiently small \(t\). Indeed, the ordered eigenvalues of a
		real symmetric matrix depend continuously on its entries; since none
		of the eigenvalues of $G$ is zero, their signs are unchanged for small
		$|t|$.
		
		\smallskip
		\noindent\emph{Bracket variations with fixed Gram matrix.}
		Let $L(t)$ and $M(t)$ be arbitrary smooth curves in
		$\operatorname{Sym}_3^+(\mathbb R)$ such that
		$L(0)=L_0$ and $M(0)=M_0$, where $L_0$ and $M_0$
		are the bracket matrices in the original oriented
		bases $e^0$ and $f^0$, respectively.
		
		By Remark~\ref{rem:su2-smooth-bracket-basis}, choosing
		the reference $Q$-orthonormal bases of $\mathfrak a$
		and $\mathfrak b$ to be
		\[
		u=e^0 A(L_0)^{-1},\qquad
		v=f^0 A(M_0)^{-1},
		\]
		we obtain smooth families of oriented bases $e(t)$
		and $f(t)$ with bracket matrices $L(t)$ and $M(t)$,
		respectively, and satisfying
		\[
		e(0)=e^0,\qquad f(0)=f^0.
		\]
		Thus $\mathcal B_t=(e(t),f(t))$ is a smooth family
		of bases of $\G$, starting at the original basis
		and realizing the prescribed bracket variations.
		
		Let $g_t$ be the Lorentzian inner product on $\G$
		whose Gram matrix in $\mathcal B_t$ is the fixed
		matrix $G$. By construction, $(g_t)$ is a smooth
		family of Lorentzian inner products satisfying
		$g_0=g$ and
		\[
		s_{g_t}=s(G,L(t),M(t)).
		\]
		Since $g$ is Ricci-flat, the first part of the lemma yields
		\[
		0=\left.\frac{d}{dt}\right|_{t=0}s_{g_t}
		=d_Ls(G,L_0,M_0)[L'(0)]
		+d_Ms(G,L_0,M_0)[M'(0)].
		\]
		Since the positive definite cone is open in
		$\operatorname{Sym}_3(\mathbb R)$, the tangent vectors $L'(0)$ and
		$M'(0)$ can be prescribed independently and arbitrarily. Hence
		\[
		d_Ls(G,L_0,M_0)=0,\qquad d_Ms(G,L_0,M_0)=0.\qedhere
		\]
	\end{proof}
	
	\paragraph{Step 2. A reduction to paired bases.}
	We now establish the linear-algebra tools needed to simplify the metric
	and its inverse. These results concern only bilinear forms and do not
	use the Lie bracket or Ricci-flatness. We use $P^{-T}=(P^{-1})^T$.
	
	\begin{proposition}[Simultaneous diagonalization by dual changes of basis]
		\label{prop:su2sq-dual-diagonalization}
		Let $A,D\in\operatorname{Sym}_n(\mathbb R)$. There exists a matrix
		$P\in GL_n(\mathbb R)$ such that $P^TAP$ and $P^{-1}DP^{-T}$ are
		diagonal if and only if $DA$ is diagonalizable over $\mathbb R$.
	\end{proposition}
	
	\begin{proof}
		If such a matrix $P$ exists, then
		\[
		(P^{-1}DP^{-T})(P^TAP)=P^{-1}DAP
		\]
		is diagonal, proving necessity.
		
		Conversely, choose $M\in GL_n(\mathbb R)$ such that $M^{-1}DAM=\Lambda$
		is real diagonal. Set $A_0=M^TAM$ and $D_0=M^{-1}DM^{-T}$.
		These matrices are symmetric, and $D_0A_0=\Lambda$. Transposing this
		identity gives $A_0D_0=\Lambda$, so $A_0$ and $D_0$ commute.
		Two commuting real symmetric matrices admit a common orthonormal
		eigenbasis. So there exists an orthogonal matrix
		$O$ such that $O^TA_0O$ and $O^TD_0O$ are diagonal.
		Taking $P=MO$ gives the required matrices.
	\end{proof}
	
	The following proposition identifies the setting in which the preceding result will be applied.
	
	\begin{proposition}\label{prop:lorentzian-block-diagonalizability}
		Let $A,D\in\operatorname{Sym}_n(\mathbb R)$. If the symmetric matrix
		\[
		G=\begin{pmatrix}A&I_n\\ I_n&D\end{pmatrix}
		\]
		is nondegenerate and has at most one negative eigenvalue, then $AD$ and $DA$ are diagonalizable over $\mathbb R$.
	\end{proposition}
	
	\begin{proof}
		Since $(AD)^T=DA$, it suffices to prove the assertion for $AD$.
		If $G$ is positive definite, then so is $A$, and
		\[
		A^{-1/2}(AD)A^{1/2}=A^{1/2}DA^{1/2}
		\]
		is symmetric. Thus $AD$ is diagonalizable over $\mathbb R$.
		We may therefore assume that $G$ has exactly one negative eigenvalue.
		
		\smallskip
		\noindent\emph{Case 1: At least one of $A,D$ is invertible.}
		By symmetry, assume that $A$ is invertible. Since $G$ has index one,
		$A$ is either positive definite or of index one. In the former case,
		the preceding argument applies. In the latter case, the Schur complement
		$S=D-A^{-1}$ is positive definite by Sylvester's law of inertia, since
		\[
		\begin{pmatrix}I_n&0\\-A^{-1}&I_n\end{pmatrix}
		G\begin{pmatrix}I_n&-A^{-1}\\0&I_n\end{pmatrix}
		=\begin{pmatrix}A&0\\0&S\end{pmatrix}.
		\]
		As $AD=I_n+AS$, we have
		\[
		S^{1/2}(AD)S^{-1/2}=I_n+S^{1/2}AS^{1/2},
		\]
		which is symmetric. Hence $AD$ is diagonalizable over $\mathbb R$.
		
		\smallskip
		\smallskip
		\noindent\emph{Case 2: Both $A$ and $D$ are singular.}
		Let $g$ be the Lorentzian inner product on $V_1\oplus V_2$,
		where $V_1=V_2=\mathbb R^n$, with Gram matrix $G$.
		Choose nonzero vectors $a\in\ker A$ and $d\in\ker D$.
		Then $(a,0)$ and $(0,d)$ are linearly independent
		isotropic vectors, and
		\[
		V_1\subset (a,0)^{\perp_g},\qquad
		V_2\subset (0,d)^{\perp_g}.
		\]
		Recall that the restriction of a Lorentzian inner
		product to the orthogonal complement of a nonzero
		isotropic vector is positive semidefinite, with radical
		equal to the line spanned by that vector.
		Consequently, for any $x\in V_1$ and $y\in V_2$,
		\[
		g((x,0),(x,0))=x^TAx\geq0,\qquad
		g((0,y),(0,y))=y^TDy\geq0,
		\]
		with equality if and only if $x\in\mathbb Ra$ and
		$y\in\mathbb Rd$, respectively.
		Thus $A$ and $D$ are positive semidefinite and
		\[
		\ker A=\mathbb Ra,\qquad \ker D=\mathbb Rd.
		\]
		Moreover, since two linearly independent isotropic
		vectors in a Lorentzian vector space cannot be
		orthogonal, we have
		\[
		a^Td=g((a,0),(0,d))\ne0.
		\]
		
		Set $\widetilde D=D+aa^T$. For every $v\in\mathbb R^n$,
		\[
		v^T\widetilde Dv=v^TDv+(a^Tv)^2\geq0,
		\]
		with equality if and only if $v\in\ker D=\mathbb Rd$
		and $a^Tv=0$. Since $a^Td\ne0$, these two conditions
		imply $v=0$. Thus $\widetilde D$ is positive definite.
		
		On the other hand, $Aa=0$ gives $A\widetilde D=AD$.
		Therefore,
		\[
		\widetilde D^{1/2}(AD)\widetilde D^{-1/2}
		=\widetilde D^{1/2}A\widetilde D^{1/2},
		\]
		which is symmetric. Hence $AD$ is diagonalizable
		over $\mathbb R$, completing the proof.
	\end{proof}

	We apply these propositions to the mixed pairing between two
	complementary subspaces. The aim is to diagonalize the metric blocks
	without mixing vectors belonging to different ideals. The following
	lemma provides this reduction under a hypothesis that will be verified
	later in the Ricci-flat case.
	
	\begin{lemma}[Paired bases]
		\label{lem:su2sq-paired-bases}
		 Consider the the following transposed linear maps
		\[
		F_{\mathfrak a}:\mathfrak a\longrightarrow\mathfrak b^*,
		\qquad a\longmapsto g(a,\cdot)|_{\mathfrak b},
		\qquad
		F_{\mathfrak b}:\mathfrak b\longrightarrow\mathfrak a^*,
		\qquad b\longmapsto g(b,\cdot)|_{\mathfrak a}.
		\]
		Suppose that $\ker F_{\mathfrak a}$ and $\ker F_{\mathfrak b}$
		are nondegenerate with respect to $g$, and put
		$r=\operatorname{rank}F_{\mathfrak a}=\operatorname{rank}F_{\mathfrak b}$.
		Then there exist oriented bases $(e_1,e_2,e_3)$ of $\mathfrak a$
		and $(f_1,f_2,f_3)$ of $\mathfrak b$ such that the planes
		\[
		\Pi_i=\operatorname{span}\{e_i,f_i\},\qquad i=1,2,3,
		\]
		are mutually $g$-orthogonal, and
		\[
		g(e_i,f_i)\neq 0\quad (1\leq i\leq r),\qquad
		g(e_i,f_i)=0\quad (r<i\leq 3).
		\]
		Exactly two of these planes are positive definite and the remaining
		one is Lorentzian. In particular, the hypothesis holds whenever the
		mixed pairing $g|_{\mathfrak a\times\mathfrak b}$ is nondegenerate.
	\end{lemma}
	
	\begin{proof}
		Put
		$
		K_{\mathfrak a}=\ker F_{\mathfrak a},\;
		K_{\mathfrak b}=\ker F_{\mathfrak b},
		$
		and set
		$
		\mathfrak a_0=\mathfrak a\cap K_{\mathfrak a}^{\perp},\;
		\mathfrak b_0=\mathfrak b\cap K_{\mathfrak b}^{\perp}.
		$
		Since the restrictions of $g$ to $K_{\mathfrak a}$ and
		$K_{\mathfrak b}$ are nondegenerate, we have the orthogonal decompositions
		\[
		\mathfrak a=K_{\mathfrak a}\overset{\perp}{\oplus}\mathfrak a_0,
		\qquad
		\mathfrak b=K_{\mathfrak b}\overset{\perp}{\oplus}\mathfrak b_0.
		\]
		Moreover, by the definition of the mixed-pairing maps,
		$
		g(K_{\mathfrak a},\mathfrak b)=g(K_{\mathfrak b},\mathfrak a)=0.
		$
		Consequently,
		\[
		\mathfrak g=K_{\mathfrak a}\overset{\perp}{\oplus}K_{\mathfrak b}
		\overset{\perp}{\oplus}(\mathfrak a_0\oplus\mathfrak b_0).
		\]
		In particular, the restriction of $g$ to $\mathfrak a_0\oplus\mathfrak b_0$
		is nondegenerate and has index at most one. Furthermore,
		\[
		\dim\mathfrak a_0=\dim\mathfrak b_0=r.
		\]
		Choose pseudo-orthonormal bases $(e_{r+1},\ldots,e_3)$ and
		$(f_{r+1},\ldots,f_3)$ of $K_{\mathfrak a}$ and $K_{\mathfrak b}$,
		respectively. The planes
		\[
		\Pi_i=\operatorname{span}\{e_i,f_i\},\qquad r<i\leq3,
		\]
		are mutually orthogonal and satisfy $g(e_i,f_i)=0$. They are also
		orthogonal to $\mathfrak a_0\oplus\mathfrak b_0$.
		
		It remains to construct the required bases of $\mathfrak a_0$ and
		$\mathfrak b_0$. If $r=0$, this step is unnecessary. Assume henceforth
		that $r\geq1$. Consider the linear map
		\[
		F_{\mathfrak a_0}:\mathfrak a_0\longrightarrow\mathfrak b_0^*,
		\qquad x\longmapsto g(x,\cdot)|_{\mathfrak b_0}.
		\]
		If $x\in\ker F_{\mathfrak a_0}$, then $x$ is orthogonal to
		$\mathfrak b_0$. Since $\mathfrak a$ is orthogonal to $K_{\mathfrak b}$,
		the vector $x$ is also orthogonal to $K_{\mathfrak b}$. Hence $x$ is
		orthogonal to $\mathfrak b=K_{\mathfrak b}\oplus\mathfrak b_0$, and therefore
		\[
		x\in K_{\mathfrak a}\cap\mathfrak a_0=\{0\}.
		\]
		Thus $F_{\mathfrak a_0}$ is injective. Since its domain and codomain
		have the same dimension $r$, it is an isomorphism.
		
		Choose an arbitrary basis $u=(u_1,\ldots,u_r)$ of $\mathfrak a_0$.
		Since $F_{\mathfrak a_0}$ is an isomorphism, the covectors
		\[
		v^i=F_{\mathfrak a_0}(u_i)=g(u_i,\cdot)|_{\mathfrak b_0},
		\qquad i=1,\ldots,r,
		\]
		form a basis of $\mathfrak b_0^*$. Let $v=(v_1,\ldots,v_r)$ be the
		basis of $\mathfrak b_0$ dual to $(v^1,\ldots,v^r)$, that is,
		$v^i(v_j)=\delta_{ij}$. By the definition of the covectors $v^i$,
		we obtain
		\[
		g(u_i,v_j)=v^i(v_j)=\delta_{ij}.
		\]
		Consequently, the Gram matrix of the restriction of $g$ to
		$\mathfrak a_0\oplus\mathfrak b_0$ in the concatenated basis $(u,v)$ is
		\[
		\mathcal G=\begin{pmatrix}A&I_r\\I_r&D\end{pmatrix},
		\qquad A=(g(u_i,u_j)),\quad D=(g(v_i,v_j)).
		\]
		Since $\mathcal G$ is nondegenerate and has index at most one,
		Propositions~\ref{prop:lorentzian-block-diagonalizability} and \ref{prop:su2sq-dual-diagonalization} imply the existence of a matrix
		$P\in GL_r(\mathbb R)$ such that $P^TAP$ and $P^{-1}DP^{-T}$
		are both diagonal. Here $P^{-T}=(P^{-1})^T$.
		
		Let $e=(e_1,\ldots,e_r)$ and $f=(f_1,\ldots,f_r)$
		be the new bases obtained from $u$ and $v$ by the
		change-of-basis matrices $P$ and $P^{-T}$, respectively.
		The Gram matrix in the new basis is
		\[
		\begin{pmatrix}P&0\\0&P^{-T}\end{pmatrix}^{T}
		\begin{pmatrix}A&I_r\\I_r&D\end{pmatrix}
		\begin{pmatrix}P&0\\0&P^{-T}\end{pmatrix}
		=\begin{pmatrix}P^TAP&I_r\\I_r&P^{-1}DP^{-T}\end{pmatrix}.
		\]
		It follows that $g(e_i,e_j)=g(f_i,f_j)=0$ for $i\neq j$ and
		$g(e_i,f_j)=\delta_{ij}$ for $1\leq i,j\leq r$.
		
		Combining these bases with the previously chosen bases of
		$K_{\mathfrak a}$ and $K_{\mathfrak b}$ (or using only the kernel
		bases if $r=0$), we obtain bases $(e_1,e_2,e_3)$ of $\mathfrak a$
		and $(f_1,f_2,f_3)$ of $\mathfrak b$ such that the planes
		\[
		\Pi_i=\operatorname{span}\{e_i,f_i\},\qquad i=1,2,3,
		\]
		are mutually orthogonal and
		\[
		g(e_i,f_i)=\begin{cases}1,&1\leq i\leq r,\\0,&r<i\leq3.\end{cases}
		\]
		If necessary, changing the sign of one vector in each incorrectly
		oriented basis restores the prescribed orientations without affecting
		the orthogonality or the nonvanishing conditions.
		Finally, each plane $\Pi_i$ is nondegenerate since their orthogonal
		direct sum is nondegenerate. As $g$ has index one, exactly one of
		these planes is Lorentzian and the remaining two are positive definite.
	\end{proof}
	
	In what follows, a pair of oriented bases
	$e=(e_1,e_2,e_3)$ of $\mathfrak a$ and
	$f=(f_1,f_2,f_3)$ of $\mathfrak b$ will be called
	a pair of \emph{paired bases} if the planes
	$\Pi_i=\operatorname{span}\{e_i,f_i\}$,
	$i=1,2,3$, are mutually $g$-orthogonal.
	
	Equivalently, $e$ and $f$ are paired bases if and only
	if the three blocks $A$, $B$ and $D$ of the Gram matrix
	\[
	G=\begin{pmatrix}A&B\\ B^T&D\end{pmatrix}
	\]
	of $g$ in the basis $(e,f)$ are diagonal.
	
	\paragraph{Scalar curvature and stationarity in paired bases.}
	Both the scalar curvature and the stationarity equations with respect
	to the bracket matrices take a particularly simple form when the
	metric admits paired bases. We shall show later that Ricci-flatness
	guarantees the existence of such bases. For the next two lemmas,
	however, we assume only that oriented paired bases
	$e=(e_1,e_2,e_3)$ and $f=(f_1,f_2,f_3)$ exist.
	
	For each $i\in\{1,2,3\}$, put
	\[
	a_i=g(e_i,e_i),\qquad b_i=g(e_i,f_i),\qquad d_i=g(f_i,f_i).
	\]
	Since the planes $\Pi_i=\operatorname{span}\{e_i,f_i\}$ form an
	orthogonal direct sum and $g$ is nondegenerate, each $\Pi_i$ is
	nondegenerate. Its Gram matrix $G_i$ and its inverse are given by
	\begin{equation}\label{eq:G}
	G_i=\begin{pmatrix}a_i&b_i\\b_i&d_i\end{pmatrix},\qquad
	G_i^{-1}=\begin{pmatrix}u_i&v_i\\v_i&w_i\end{pmatrix}
	=\frac{1}{\Delta_i}\begin{pmatrix}d_i&-b_i\\-b_i&a_i\end{pmatrix},
	\quad \Delta_i=a_id_i-b_i^2\ne0.
	\end{equation}
	Thus $u_i=d_i/\Delta_i$, $v_i=-b_i/\Delta_i$ and
	$w_i=a_i/\Delta_i$. It is convenient to introduce the scale-invariant
	parameters
	\begin{equation}\label{eq:su2sq-k-def}
		k_i=a_iu_i=d_iw_i=1+\frac{b_i^2}{\Delta_i}.
	\end{equation}
	In particular,
	\begin{equation}\label{eq:bi}
	b_iv_i=1-k_i,\qquad u_iw_i-v_i^2=\frac{1}{\Delta_i},
	\qquad k_i=1\ \Longleftrightarrow\ b_i=0.
	\end{equation}
	Since exactly two of the planes are positive definite and the remaining
	one is Lorentzian, we have $\Delta_i>0$ on the positive definite planes
	and $\Delta_i<0$ on the Lorentzian plane. Consequently, $k_i\geq1$
	in the former case and $k_i\leq1$ in the latter, with equality precisely
	when $b_i=0$. These observations are independent of the ordering of
	the planes. We will sometimes label them according to the vanishing
	of the mixed coefficients and later according to their signatures.
	
	Finally, in the ordered basis $(e,f)=(e_1,e_2,e_3,f_1,f_2,f_3)$,
	the Gram matrix of $g$ and its inverse take the block forms
	\[
	G=\begin{pmatrix}A&B\\B&D\end{pmatrix},\qquad
	G^{-1}=\begin{pmatrix}U&V\\V&W\end{pmatrix},
	\]
	where all six blocks are diagonal and are given by
	\[
	\begin{aligned}
		A&=\operatorname{diag}(a_1,a_2,a_3),&
		B&=\operatorname{diag}(b_1,b_2,b_3),&
		D&=\operatorname{diag}(d_1,d_2,d_3),\\
		U&=\operatorname{diag}(u_1,u_2,u_3),&
		V&=\operatorname{diag}(v_1,v_2,v_3),&
		W&=\operatorname{diag}(w_1,w_2,w_3).
	\end{aligned}
	\]
	
	\begin{lemma}[Scalar curvature in paired coordinates]
		\label{lem:su2sq-paired-scalar}
		With the above notation, set $\ell_i=L_{ii}>0$
		and $m_i=M_{ii}>0$ for $i=1,2,3$.
		Then the scalar curvature of $g$ is given by
		\begin{equation}\label{eq:su2sq-paired-scalar}
			s_g=\sum_{\rm cyc}\Bigl(
			u_i\ell_j\ell_k+w_im_jm_k
			-\tfrac12 a_i u_ju_k\ell_i^2
			-\tfrac12 d_i w_jw_km_i^2
			-b_i v_jv_k\ell_i m_i\Bigr)
			+\sum_{i<j}q_{ij}(L_{ij},M_{ij}),
		\end{equation}
		where the first sum runs over the three cyclic
		permutations of $(1,2,3)$ and, for each $i<j$,
		\begin{equation}\label{eq:su2full-off}
			q_{ij}(x,y)
			=-\tfrac12(2+k_i+k_j)(u_kx^2+w_ky^2)
			-v_k(2-k_i-k_j)xy,
		\end{equation}
		with $k$ denoting the complementary index.
	\end{lemma}
	
	\begin{proof}
		Recall from \eqref{eq:su2full-scalar} that the scalar curvature is
		given by
		\[
		\begin{aligned}
			s_g={}&\operatorname{tr}(UC(L))+\operatorname{tr}(WC(M))
			-\tfrac12\operatorname{tr}(ALC(U)L)
			-\tfrac12\operatorname{tr}(DMC(W)M)
			-\operatorname{tr}(B^TLC(V)M).
		\end{aligned}
		\]
		Since $U$ and $W$ are diagonal, we have
		\[
		\operatorname{tr}(UC(L))
		=\sum_{\rm cyc}u_i(\ell_j\ell_k-L_{jk}^2),\qquad
		\operatorname{tr}(WC(M))
		=\sum_{\rm cyc}w_i(m_jm_k-M_{jk}^2).
		\]
		Moreover, the cofactor matrices of $U,V,W$ are diagonal,
		with respective $i$th diagonal entries $u_ju_k$, $v_jv_k$
		and $w_jw_k$, where $(i,j,k)$ is a cyclic permutation of $(1,2,3)$.
		Since $A$ and $C(U)$ are diagonal and $L$ is symmetric,
		\[
		\operatorname{tr}(ALC(U)L)
		=\sum_{p,q=1}^3 a_p C(U)_{qq}L_{pq}^2.
		\]
		Separating the terms with $p=q$ from those with $p\ne q$ and
		using $L_{ij}=L_{ji}$, we obtain
		\[
		\begin{aligned}
			\operatorname{tr}(ALC(U)L)
			&=\sum_{\rm cyc}a_i u_ju_k\ell_i^2
			+\sum_{i<j}u_k(a_i u_i+a_j u_j)L_{ij}^2\\
			&=\sum_{\rm cyc}a_i u_ju_k\ell_i^2
			+\sum_{i<j}u_k(k_i+k_j)L_{ij}^2.
		\end{aligned}
		\]
		Similarly,
		\[
		\operatorname{tr}(DMC(W)M)
		=\sum_{\rm cyc}d_i w_jw_km_i^2
		+\sum_{i<j}w_k(k_i+k_j)M_{ij}^2.
		\]
		Finally, since $B^T=B$ and both $L$ and $M$ are symmetric,
		\[
		\begin{aligned}
			\operatorname{tr}(B^TLC(V)M)
			&=\sum_{p,q=1}^3 b_p C(V)_{qq}L_{pq}M_{pq}\\
			&=\sum_{\rm cyc}b_i v_jv_k\ell_i m_i
			+\sum_{i<j}v_k(b_i v_i+b_j v_j)L_{ij}M_{ij}\\
			&=\sum_{\rm cyc}b_i v_jv_k\ell_i m_i
			+\sum_{i<j}v_k(2-k_i-k_j)L_{ij}M_{ij}.
		\end{aligned}
		\]
		In each sum over $i<j$, $k$ denotes the complementary index.
		Substituting these expressions into the scalar curvature formula
		and collecting the terms involving the diagonal entries of $L$ and $M$
		yields the first sum in \eqref{eq:su2sq-paired-scalar}.
		For each $i<j$, the remaining terms involving $L_{ij}$ and $M_{ij}$ are
		\[
		-\tfrac12(2+k_i+k_j)(u_kL_{ij}^2+w_kM_{ij}^2)
		-v_k(2-k_i-k_j)L_{ij}M_{ij},
		\]
		which is precisely $q_{ij}(L_{ij},M_{ij})$ as defined in
		\eqref{eq:su2full-off}. This proves the formula.
	\end{proof}
	
	The important feature of this formula is the separation between the
	diagonal entries of $L,M$ and the three pairs of off-diagonal entries.
	Differentiating therefore gives independent homogeneous linear systems.
	
	\begin{lemma}[Stationarity in paired coordinates]
		\label{lem:su2sq-stationarity}
		Suppose that $g$ is Ricci-flat and admits oriented paired bases.
		With the notation of Lemma~\ref{lem:su2sq-paired-scalar}, for every
		permutation $(i,j,k)$ of $(1,2,3)$,
		\begin{align}
			u_j\ell_k+u_k\ell_j
			&=a_i u_ju_k\ell_i+b_i v_jv_km_i,\notag\\
			w_jm_k+w_km_j
			&=d_i w_jw_km_i+b_i v_jv_k\ell_i.
			\label{eq:su2full-diag}
		\end{align}
		Moreover, for every $i<j$ and complementary index $k$,
		\begin{align}
			(2+k_i+k_j)u_k L_{ij}+(2-k_i-k_j)v_k M_{ij}&=0,\notag\\
			(2-k_i-k_j)v_k L_{ij}+(2+k_i+k_j)w_k M_{ij}&=0.
			\label{eq:su2sq-off-stationarity}
		\end{align}
		
	\end{lemma}
	
	\begin{proof}
		By Lemma~\ref{lem:su2sq-bracket-stationarity}, the differential of
		$s(G,L,M)$ with respect to $L$ and $M$ vanishes at a Ricci-flat
		metric. The cone of positive definite symmetric matrices is open,
		so the diagonal and independent off-diagonal entries may be varied
		independently. Differentiating \eqref{eq:su2sq-paired-scalar} with
		respect to $\ell_i$ and $m_i$ gives \eqref{eq:su2full-diag}.
		Differentiating $q_{ij}$ with respect to its two arguments gives
		\eqref{eq:su2sq-off-stationarity}.
	\end{proof}
	
	\paragraph{Step 3. Ricci-flatness forces the mixed pairing to be nondegenerate.}
	The stationarity equations derived above take a particularly simple
	form in paired bases. We now show that Ricci-flatness guarantees the
	existence of such bases by forcing the mixed pairing to be nondegenerate.
	
	\begin{lemma}[The mixed pairing has maximal rank]
		\label{lem:su2sq-mixed-rank}
		If $g$ is Ricci-flat, then the map
		$F_{\mathfrak a}:\mathfrak a\longrightarrow\mathfrak b^*$
		is bijective. In particular, $g$ admits oriented paired bases.
	\end{lemma}
	
	\begin{proof}
		Suppose that $g$ is Ricci-flat and that
		$
		r=\operatorname{rank}F_{\mathfrak a}
		=\operatorname{rank}F_{\mathfrak b}\leq2.
		$
		Put $E=\ker F_{\mathfrak a}$ and $F=\ker F_{\mathfrak b}$.
		In oriented bases of the two ideals, write
		\[
		G=\begin{pmatrix}A&B\\B^T&D\end{pmatrix},\qquad
		G^{-1}=\begin{pmatrix}U&V\\V^T&W\end{pmatrix}.
		\]
		Note that
		$\dim E=\dim F=3-r\geq1$.
		We distinguish two cases.
		
		\medskip\noindent\emph{Case 1: Both $E$ and $F$ are nondegenerate.}
		By Lemma~\ref{lem:su2sq-paired-bases}, we may choose oriented
		paired bases and use the notations \eqref{eq:G}-\eqref{eq:bi}. Since $r\leq2$, we have $b_1b_2b_3=0$ and hence
		$b_i v_jv_k=0$ whenever $\{i,j,k\}=\{1,2,3\}$.
		The stationarity equations \eqref{eq:su2full-diag} therefore reduce to
		\begin{equation}\label{eq:mixed-rank-reduced}
			\begin{aligned}
				u_j\ell_k+u_k\ell_j&=a_i u_ju_k\ell_i,\\
				w_jm_k+w_km_j&=d_i w_jw_km_i.
			\end{aligned}
		\end{equation}
		All $u_i$ and $w_i$ are nonzero. Indeed, if $u_1=0$,
		the first equation for $i=2,3$, together with $\ell_1>0$,
		gives $u_2=u_3=0$. This would make the first coordinate
		subspace of $\mathfrak g^*$ a three-dimensional totally isotropic
		subspace for the Lorentzian cometric, which is impossible.
		The same argument applies to the other $u_i$ and to the $w_i$.
		
		Putting $x_i=\ell_i/u_i$ and $y_i=m_i/w_i$ and dividing
		\eqref{eq:mixed-rank-reduced} by $u_ju_k$ and $w_jw_k$,
		respectively, we obtain
		\begin{equation}\label{eq:mixed-rank-xy}
			x_j+x_k=k_i x_i,\qquad y_j+y_k=k_i y_i.
		\end{equation}
		After a simultaneous relabeling of the paired bases (and, if
		necessary, sign changes to preserve their orientations), we may
		assume that $b_3=0$, so that $k_3=1$. The equations for the $x_i$
		then give
		\[
		x_3=x_1+x_2,\qquad (k_1-1)x_1=2x_2,\qquad
		(k_2-1)x_2=2x_1.
		\]
		Since $x_1x_2\ne0$, we deduce that
		\[
		(k_1-1)(k_2-1)=4,
		\qquad\text{or equivalently}\qquad
		\frac{b_1^2b_2^2}{\Delta_1\Delta_2}=4.
		\]
		In particular, $b_1b_2\ne0$ and $\Delta_1,\Delta_2$ have the
		same sign. Since only one of the three paired planes is Lorentzian,
		we must have $\Delta_1,\Delta_2>0$. Thus $\Pi_1$ and $\Pi_2$
		are positive definite, and consequently
		$x_1,x_2,y_1,y_2>0$. By \eqref{eq:mixed-rank-xy},
		\[
		x_3=x_1+x_2>0,\qquad y_3=y_1+y_2>0.
		\]
		It follows that $u_3=\ell_3/x_3>0$ and $w_3=m_3/y_3>0$.
		As $b_3=0$, we  have  $\De_3=a_3d_3=\frac1{u_3w_3}>0$. Hence all three paired planes are positive
		definite, contradicting the Lorentzian signature of $g$.
		
	\medskip\noindent
	\emph{Case 2: At least one of $E$ and $F$ is degenerate.}
	Interchanging the two ideals if necessary, assume that $E$ is
	degenerate and choose $0\ne x\in E\cap E^{\perp_g}$.
	Then $x$ is isotropic and $\mathfrak b\subset x^{\perp_g}$.
	Since $\mathfrak b\cap\mathbb R x=\{0\}$ and the restriction of
	$g$ to $x^{\perp_g}$ is positive semidefinite with radical
	$\mathbb R x$, the restriction of $g$ to $\mathfrak b$ is positive
	definite. In particular, $D$ is positive definite.
	
	\smallskip\noindent
	\emph{First change of basis: normalization of $D$.}
	Let $P=D^{-1/2}$ and replace the basis of $\mathfrak b$ by the
	basis obtained via the change-of-basis matrix $P$, leaving the
	basis of $\mathfrak a$ unchanged. The corresponding Gram matrix is
	\[
	\begin{pmatrix}I_3&0\\0&P\end{pmatrix}^{T}
	G
	\begin{pmatrix}I_3&0\\0&P\end{pmatrix}
	=\begin{pmatrix}A&BP\\P^TB^T&I_3\end{pmatrix}.
	\]
	Since $\det P>0$, the new basis of $\mathfrak b$ is oriented.
	Retaining the same notation for the metric and cometric blocks
	in the new bases, we may thus assume that
	\[
	G=\begin{pmatrix}A&B\\B^T&I_3\end{pmatrix}.
	\]
	Let $E_c$ and $F_c$ denote the coordinate subspaces of $\mathbb R^3$
	corresponding to $E$ and $F$ in the current bases of
	$\mathfrak a$ and $\mathfrak b$, respectively. Then
	\[
	E_c=\ker B^T,\qquad F_c=\ker B.
	\]
	Set $S=A-BB^T$. By the Schur complement formula, $S$ is
	invertible and
	\[
	U=S^{-1},\qquad V=-S^{-1}B,\qquad W=I_3+B^TS^{-1}B.
	\]
	In particular, $\ker V=\ker B=F_c$.
	
	\smallskip\noindent
	\emph{The eigenvalue $1$ of $W$.}
	Let $\xi\in\mathbb R^3$ be the coordinate column vector of $x$
	in the current basis of $\mathfrak a$. Since $x\in E$,
	we have $B^T\xi=0$. Moreover, since $g(x,E)=0$,
	\[
	\zeta^TS\xi=\zeta^TA\xi=0,
	\qquad \zeta\in E_c.
	\]
	Thus, taking the orthogonal complement with respect to the
	standard Euclidean inner product on $\mathbb R^3$, we get
	\[
	S\xi\in(\ker B^T)^\perp=\operatorname{Im}B.
	\]
	Choose $\eta\in\mathbb R^3$ such that $S\xi=B\eta$.
	Since $S$ is invertible and $\xi\ne0$, we have $\eta\notin F_c$.
	On the other hand,
	\[
	(W-I_3)\eta=B^TS^{-1}B\eta=B^T\xi=0.
	\]
	Since $F_c\subset\ker(W-I_3)$, it follows that
	\[
	F_c\oplus\mathbb R\eta\subset\ker(W-I_3),
	\qquad
	\dim\ker(W-I_3)\geq\dim F_c+1\geq2.
	\]
	
	\smallskip\noindent
	\emph{Second change of basis: diagonalization of $W$.}
	Since $W$ is symmetric and $F_c\subset\ker(W-I_3)$, we may choose
	an orthonormal eigenbasis of $W$ adapted to $F_c$ and whose first
	two vectors belong to $\ker(W-I_3)$. By changing the sign of one
	of its vectors if necessary, we may assume that the matrix $O$
	whose columns are these eigenvectors belongs to $SO(3)$. Thus
	\[
	O^TWO=\operatorname{diag}(1,1,w_3).
	\]
	Replace the current basis of $\mathfrak b$ by the basis obtained
	via the change-of-basis matrix $O$, again leaving the basis of
	$\mathfrak a$ unchanged. Since $O^{-1}=O^T$, the Gram matrix and its
	inverse become, respectively,
	\[
	\begin{pmatrix}A&BO\\O^TB^T&I_3\end{pmatrix},\qquad
	\begin{pmatrix}U&VO\\O^TV^T&O^TWO\end{pmatrix}.
	\]
	Retaining the same notation for the transformed blocks and for
	the coordinate subspace $F_c$ (which is now $O^TF_c$ in terms of
	its previous coordinates), we have achieved
	\[
	D=I_3,\qquad W=\operatorname{diag}(1,1,w_3),\qquad
	\ker V=\ker B=F_c,
	\]
	where $F_c$ is spanned by a subset of the standard coordinate
	vectors of $\mathbb R^3$.
		
		\smallskip\noindent
	\smallskip\noindent
	\emph{A single variation of the bracket matrix $M$.}
	Let $H=\operatorname{diag}(1,1,0)$ and consider the variation
	$M(t)=M+tH$. Since $M$ is positive definite, so is $M(t)$
	for sufficiently small $|t|$.
	
	Differentiating the scalar curvature formula
	\eqref{eq:su2full-scalar} with respect to $t$ at $t=0$,
	and recalling that $D=I_3$, we obtain
	\[
	\begin{aligned}
		\left.\frac{d}{dt}\right|_{t=0}s(G,L,M(t))
		={}&\left.\frac{d}{dt}\right|_{t=0}
		\operatorname{tr}(WC(M(t)))
		-\operatorname{tr}(HC(W)M)
		-\operatorname{tr}(B^TLC(V)H).
	\end{aligned}
	\]
	Here we have used the identity
	\[
	\operatorname{tr}(MC(W)H)=\operatorname{tr}(HC(W)M),
	\]
	which follows from the symmetry of $M$, $C(W)$ and $H$
	and the invariance of the trace under transposition.
	
	We now compute each of these three terms.
	Writing $m_i=M_{ii}>0$ and using
	$W=\operatorname{diag}(1,1,w_3)$, we get
	\begin{align*}
	\left.\frac{d}{dt}\right\vert_{t=0}
	\operatorname{tr}(WC(M(t)))&=\left.\frac{d}{dt}\right\vert_{t=0}\left(C(M(t))_{11}+C(M(t))_{22}+w_3C(M(t))_{33}\right)\\
	&=\left.\frac{d}{dt}\right\vert_{t=0}\left((m_2+t)m_3-M_{23}^2
	+(m_1+t)m_3-M_{13}^2
	+w_3\big((m_1+t)(m_2+t)-M_{12}^2\big)\right)\\
	&=2m_3+w_3(m_1+m_2).
	\end{align*}
	Moreover, since $C(W)=\operatorname{diag}(w_3,w_3,1)$
	and $H=\operatorname{diag}(1,1,0)$, we have
	\[
	\operatorname{tr}(HC(W)M)=w_3(m_1+m_2).
	\]
	Finally, we claim that $\operatorname{tr}(B^TLC(V)H)=0$.
	Indeed, since $\det V=0$, the cofactor identity gives
	\[
	C(V)V^T=0.
	\]
	On the other hand, since $\ker V=\ker B=F_c$, we have
	\[
	\operatorname{Im}V^T=\operatorname{Im}B^T
	=F_c^{\perp_{\mathrm{eucl}}}.
	\]
	Thus $C(V)$ vanishes on $F_c^{\perp_{\mathrm{eucl}}}$.
	Recall that the eigenbasis of $W$ was chosen to be adapted to
	$F_c$. Thus, denoting by $(\varepsilon_1,\varepsilon_2,\varepsilon_3)$
	the standard basis of $\mathbb R^3$, there exists a subset
	$I\subset\{1,2,3\}$ such that
	\[
	F_c=\operatorname{span}\{\varepsilon_i:i\in I\},
	\qquad
	F_c^{\perp_{\mathrm{eucl}}}
	=\operatorname{span}\{\varepsilon_j:j\notin I\}.
	\]
	Since $H$ is diagonal, it preserves each coordinate line and hence
	$F_c^{\perp_{\mathrm{eucl}}}$. Using
	$\operatorname{Im}B^T=F_c^{\perp_{\mathrm{eucl}}}
	\subset\ker C(V)$, we obtain
	\[
	\operatorname{Im}(HB^T)
	\subset F_c^{\perp_{\mathrm{eucl}}}
	\subset\ker C(V).
	\]
	Therefore $C(V)HB^T=0$, and consequently
	\[
	\operatorname{tr}(B^TLC(V)H)
	=\operatorname{tr}(C(V)HB^TL)=0.
	\]
	Combining these three identities, we obtain
	\[
	\left.\frac{d}{dt}\right|_{t=0}s(G,L,M(t))
	=2m_3>0,
	\]
	which contradicts stationarity with respect to $M$.
	
	Both cases lead to a contradiction. Hence $r=3$, and
	the last assertion follows from
	Lemma~\ref{lem:su2sq-paired-bases}.
	\end{proof}
	
	\paragraph{Step 4. Proof of Theorem~\ref{thm:su2sq-no-rf-full}.}
	\begin{proof}[Proof of Theorem~\ref{thm:su2sq-no-rf-full}]
		Suppose, towards a contradiction, that $g$ is a left-invariant
		Ricci-flat Lorentzian metric. By Lemmas~\ref{lem:su2sq-mixed-rank}
		and \ref{lem:su2sq-paired-bases}, there exist oriented bases
		$e=(e_1,e_2,e_3)$ of $\mathfrak a$ and $f=(f_1,f_2,f_3)$ of
		$\mathfrak b$ such that
		\[
		\mathfrak g=\Pi_1\overset{\perp}{\oplus}\Pi_2
		\overset{\perp}{\oplus}\Pi_3,\qquad
		\Pi_i=\operatorname{span}\{e_i,f_i\},
		\]
		and $b_i=g(e_i,f_i)\ne0$ for all $i$. Relabeling the planes and
		restoring the prescribed orientations by sign changes if necessary,
		we may assume that $\Pi_1,\Pi_2$ are positive definite and $\Pi_3$
		is Lorentzian. With the notation of the preceding lemmas,
		\[
		\Delta_1,\Delta_2>0>\Delta_3,\qquad b_1b_2b_3\ne0.
		\]
		Recall the parameters
		\begin{equation}\label{eq:su2sq-k-defbis}
		u_i=d_i/\De_i,\; v_i=-b_i/\De_i,\; w_i=a_i/\De_i\esp 	k_i=a_iu_i=d_iw_i=1+\frac{b_i^2}{\Delta_i}.
		\end{equation}
		The inequalities are now strict:
		\begin{equation}\label{eq:su2sq-k-sign-prelim}
			k_1,k_2>1,\qquad k_3<1.
		\end{equation}
		In particular, $u_1,u_2,w_1,w_2>0$.
		
		By Lemma~\ref{lem:su2sq-stationarity}, the six diagonal entries
		$\ell_i=L_{ii}$ and $m_i=M_{ii}$, all strictly positive, satisfy
		\begin{equation}\label{eq:su2sq-main-diag-system}
			\begin{aligned}
				u_j\ell_k+u_k\ell_j&=a_i u_ju_k\ell_i+b_i v_jv_km_i,\\
				w_jm_k+w_km_j&=d_i w_jw_km_i+b_i v_jv_k\ell_i,
			\end{aligned}
		\end{equation}
		for every permutation $(i,j,k)$ of $(1,2,3)$. The off-diagonal
		entries satisfy the three independent systems
		\eqref{eq:su2sq-off-stationarity}. We will not need them: the six
		equations \eqref{eq:su2sq-main-diag-system}, together with strict
		positivity of the diagonal bracket entries, already lead to a
		contradiction. We distinguish three cases according to the sign of $k_3$.
		
		\medskip\noindent\emph{Case 1: $k_3=0$.}
		Here $a_3d_3=k_3\Delta_3=0$. Interchanging the ideals if necessary,
		we may assume that $d_3=0$, so $u_3=d_3/\Delta_3=0$.
		Put $b=b_1b_2b_3\ne0$. Since $v_i=-b_i/\Delta_i$, for distinct
		indices $i,j,k$ we have
		\[
		b_iv_jv_k=\frac{b}{\Delta_j\Delta_k}.
		\]
		The first equation of \eqref{eq:su2sq-main-diag-system} for $i=1$
		reduces to
		\[
		u_2\ell_3=\frac{b}{\Delta_2\Delta_3}m_1.
		\]
		The left-hand side and $m_1$ are positive, while
		$\Delta_2\Delta_3<0$. It follows that $b<0$.
		On the other hand, the second equation for $i=3$, using $d_3=0$,
		reduces to
		\[
		w_1m_2+w_2m_1=\frac{b}{\Delta_1\Delta_2}\ell_3.
		\]
		The left-hand side is positive, whereas the right-hand side is
		negative. This contradiction excludes $k_3=0$.
		
		\medskip\noindent\emph{A common reduction for the remaining cases.}
		Since $k_i\ne0$ for all $i$, the relations $k_i=a_iu_i=d_iw_i$
		show that all $a_i,d_i,u_i,w_i$ are nonzero. We can therefore put
		\[
		x_i=\frac{\ell_i}{u_i},\qquad y_i=\frac{m_i}{w_i},\qquad
		\beta=\frac{\det B}{\det D},\qquad
		\gamma=\frac{\det B}{\det A}.
		\]
		Dividing the two equations in \eqref{eq:su2sq-main-diag-system}
		by $u_ju_k$ and $w_jw_k$, respectively, gives
		\begin{equation}\label{eq:su2sq-main-reduced-system}
			x_j+x_k=k_i(x_i+\beta y_i),\qquad
			y_j+y_k=k_i(y_i+\gamma x_i).
		\end{equation}
		To see the mixed coefficient explicitly, observe that
		\[
		\frac{b_iv_jv_km_i}{u_ju_k}
		=\frac{b_1b_2b_3}{d_jd_k}m_i
		=\beta d_im_i=\beta k_i y_i.
		\]
		The other mixed coefficient follows by interchanging the ideals.
		Moreover,
		\[
		\beta\gamma=\prod_{i=1}^3\frac{b_i^2}{a_id_i}
		=\prod_{i=1}^3\frac{k_i-1}{k_i}.
		\]
		Thus the signs of the parameters $k_i$ also control the coupling
		between the two sets of unknowns.
		
		\medskip\noindent\emph{Case 2: $0<k_3<1$.}
		In this case $K=\operatorname{diag}(k_1,k_2,k_3)$ is positive
		definite and $\beta\gamma<0$. Let $J$ be the $3\times3$ matrix
		all of whose entries are $1$, and regard $x=(x_i)$ and $y=(y_i)$
		as column vectors. The two equations
		\eqref{eq:su2sq-main-reduced-system} can be written as
		\[
		(J-I_3)x=K(x+\beta y),\qquad
		(J-I_3)y=K(y+\gamma x).
		\]
		Set $T=K^{-1}(J-I_3)-I_3$. We obtain
		$Tx=\beta y$ and $Ty=\gamma x$, hence
		\[
		T^2x=\beta\gamma x.
		\]
		But $T$ is similar to the real symmetric matrix
		\[
		K^{1/2}TK^{-1/2}=K^{-1/2}(J-I_3)K^{-1/2}-I_3.
		\]
		It follows from the spectral theorem that all eigenvalues of $T$
		are real, and therefore all eigenvalues of $T^2$ are nonnegative.
		Since $x\ne0$ and $\beta\gamma<0$, this is impossible.
		
		\medskip\noindent\emph{Case 3: $k_3<0$.}
		We show that this last case is also impossible, by a direct inequality.
		
		\smallskip\noindent\emph{Normalization of the metric.}
		Since $a_3d_3=k_3\Delta_3>0$, the two coefficients $a_3,d_3$
		have the same nonzero sign. On the first two planes both coefficients
		are positive. Rescale the two bases separately by replacing each
		$e_i$ with $e_i/\sqrt{|a_i|}$ and each $f_i$ with
		$f_i/\sqrt{|d_i|}$. These changes preserve the orientations,
		so the new bracket matrices remain positive definite. They also
		preserve pairedness and the parameters $k_i$, because the ratio
		$b_i^2/\Delta_i$ is unchanged by independent rescalings of the two
		vectors in a plane. From now on all coefficients refer to the new bases.
		The Gram matrices take the form
		\[
		G_i=\sigma_i\begin{pmatrix}1&h_i\\h_i&1\end{pmatrix},\qquad
		\sigma_1=\sigma_2=1,\quad \sigma_3\in\{-1,1\},
		\]
		where $h_i$ is the new mixed coefficient divided by $\sigma_i$.
		Since the determinants are $1-h_i^2$, the signature and full-rank
		conditions become
		\[
		0<|h_1|,|h_2|<1<|h_3|.
		\]
		Inverting $G_i$ gives
		\[
		k_i=\frac{1}{1-h_i^2},\qquad
		u_i=w_i=\sigma_i k_i,\qquad v_i=-h_i u_i.
		\]
		Moreover $a_i=d_i=\sigma_i$ and $b_i=\sigma_i h_i$, so
		$\beta=\gamma=h_1h_2h_3$.
		
		\smallskip\noindent\emph{A three-dimensional system.}
		In these normalized bases, define $x_i,y_i$ as above and put
		\[
		t=1+h_1h_2h_3,\qquad X_i=x_i+y_i=\frac{\ell_i+m_i}{u_i}.
		\]
		Adding the two equations in \eqref{eq:su2sq-main-reduced-system}
		yields
		\begin{equation}\label{eq:su2sq-sum-system}
			X_j+X_k=tk_iX_i.
		\end{equation}
		We have $X_1,X_2>0$ and $X_3\ne0$. If $X_3>0$, the equation
		for $i=1$ implies $t>0$, but the equation for $i=3$ implies
		$t<0$ because $k_3<0$. Hence $X_3<0$. The equation for $i=3$
		then gives $t>0$. In particular, $u_3<0$, which also shows that
		$\sigma_3=1$; this additional sign information is not needed below.
		
		Put $z=-1/(tk_3)>0$. Equation \eqref{eq:su2sq-sum-system} for
		$i=3$ gives $X_3=-z(X_1+X_2)$. Substitution into the equations
		for $i=1,2$ gives
		\[
		(tk_1+z)X_1=(1-z)X_2,\qquad
		(tk_2+z)X_2=(1-z)X_1.
		\]
		Multiplying these equations and canceling the positive factor
		$X_1X_2$ gives $(tk_1+z)(tk_2+z)=(1-z)^2$. Expanding and
		canceling $z^2$, we obtain
		\begin{equation}\label{eq:su2sq-final-identity}
			1=t^2k_1k_2+zt(k_1+k_2)+2z.
		\end{equation}
		
		\smallskip\noindent\emph{The final inequality.}
		We now prove that the right-hand side of
		\eqref{eq:su2sq-final-identity} is strictly larger than one.
		Put $a=|h_1|$, $b=|h_2|$ and $c=|h_3|$, so $0<a,b<1<c$.
		Then
		\[
		k_1=\frac1{1-a^2},\quad k_2=\frac1{1-b^2},\quad
		k_3=-\frac1{c^2-1},\quad z=\frac{c^2-1}{t},\quad t=1\pm abc.
		\]
		Since $(1+abc)^2\geq(1-abc)^2$ and $(1-a^2)(1-b^2)>0$, we have
		\begin{align*}
			t^2k_1k_2+zt(k_1+k_2)
			&=\frac{t^2+(c^2-1)(2-a^2-b^2)}{(1-a^2)(1-b^2)}\\
			&\geq\frac{(1-abc)^2+(c^2-1)(2-a^2-b^2)}
			{(1-a^2)(1-b^2)}.
		\end{align*} 
		To show that this fraction is strictly greater than $1$,
		put
		\[
		R(c)=(1-abc)^2+(c^2-1)(2-a^2-b^2)
		-(1-a^2)(1-b^2).
		\]
		Observe that
		\[
		R(1)=(1-ab)^2-(1-a^2)(1-b^2)=(a-b)^2.
		\]
		Moreover,
		\[
		R'(c)
		=2c\bigl(1+(1-a^2)(1-b^2)\bigr)-2ab.
		\]
		Since $0\leq a,b<1$, for every $c\geq1$ we have
		\[
		R'(c)\geq 2(c-ab)>0.
		\]
		Thus $R$ is strictly increasing on $[1,+\infty)$.
		Consequently, since $c>1$,
		\[
		R(c)>R(1)=(a-b)^2\geq0,
		\]
		which proves the desired inequality.
		
		The square term is nonnegative. The bracketed expression is strictly
		positive, since $c+1>2$, $1+(1-a^2)(1-b^2)>1$ and $ab<1$.
		As $c-1>0$, we conclude that $R(c)>0$. Hence
		\[
		t^2k_1k_2+zt(k_1+k_2)>1.
		\]
		Together with $z>0$, this contradicts
		\eqref{eq:su2sq-final-identity}.
		
		All three cases allowed by $k_3<1$ have been excluded. This proves
		Theorem~\ref{thm:su2sq-no-rf-full}.
	\end{proof}

	Combining Theorems~\ref{thm:dim6-reduction-su2sq}
	and~\ref{thm:su2sq-no-rf-full} with
	Theorem~\ref{thm:low-dimensions-flat} completes
	the proof of Theorem~\ref{main}.
	
	
	\section{Conclusion and Further Perspectives}
	
	The main purpose of this work is to initiate a systematic study of
	compact homogeneous Ricci-flat Lorentzian manifolds, rather than merely
	to establish the flatness conjecture in low dimensions. The structural
	results obtained in the first part of the paper are independent of the
	dimension and provide several algebraic obstructions to the existence
	of nonflat examples. Their application, together with the nonexistence
	of left-invariant Ricci-flat Lorentzian metrics on
	$\mathrm{SU}(2)\times\mathrm{SU}(2)$, establishes the conjecture in
	dimensions at most six.
	
	\medskip
	\noindent\textbf{Dimension seven.}
	The methods developed in this paper can be pushed further. We have also
	obtained an affirmative answer to the conjecture in dimension seven.
	Since the proof is substantially longer and involves more technical
	computations, we do not include its details here, but outline its main
	steps for the interested reader.
	
	Suppose that $G/K$ is a seven-dimensional compact homogeneous Lorentzian
	manifold with a Ricci-flat, nonflat metric, where $G$ is compact and
	connected and acts almost effectively. Our structural results imply that
	\[
	\dim\D(\m)\in\{6,7\}.
	\]
	If $\dim\D(\m)=6$, then $Z(\m)$ is one-dimensional. By combining the
	semisimple derived subgroup of $G$ with a suitable central circle, one
	obtains a transitive group with a one-dimensional center. An analysis of
	its isotropy representation, analogous to that carried out in dimension
	six, shows that $G/K$ admits a finite homogeneous covering by
	$S^1\times\mathrm{SU}(2)\times\mathrm{SU}(2)$ endowed with a left-invariant
	Lorentzian metric.
	
	If $\dim\D(\m)=7$, then $Z(\m)=0$ and the semisimple derived subgroup of
	$G$ acts transitively. Working with this semisimple presentation and
	connected isotropy, write $\m=\m^K\oplus^{\perp_Q}V$. An analysis of the
	isotropy representation leaves only the possibilities $\dim V=4$ and
	$\dim V=6$. The latter is excluded by combining the obstruction to
	one-form factors of the bracket three-form with the diagonal Ricci
	formula. The former reduces to the Aloff--Wallach space
	\[
	N_{1,1}=\mathrm{SU}(3)/
	\{\operatorname{diag}(e^{it},e^{it},e^{-2it}):t\in\mathbb R\},
	\]
	which can be ruled out by a direct analysis of the invariant Ricci
	equations.
	
	Finally, the nonexistence of left-invariant Ricci-flat Lorentzian metrics
	on $S^1\times\mathrm{SU}(2)\times\mathrm{SU}(2)$ follows from the stronger
	bracket-stationarity obstruction established in the six-dimensional case.
	Indeed, the center must be spacelike. Writing the metric in terms of a
	Lorentzian metric $h$ on the semisimple factor and a one-form $\alpha$,
	its scalar curvature is
	\[
	s_g=s_h-\tfrac12\langle d\alpha,d\alpha\rangle_h,
	\]
	where the pairing on two-forms is the determinant pairing and the central
	vector is normalized to have unit length. The differential on the
	semisimple Lie algebra induces an isomorphism from its dual onto the
	sum of the spaces of two-forms on its two simple ideals. Consequently,
	one can vary the two bracket matrices while keeping the metric matrix
	of $h$ and the coefficients of $d\alpha$ fixed in moving bases.
	Ricci-flatness would then imply precisely the bracket-stationarity
	conditions excluded in dimension six.
	
	\medskip
	The general conjecture remains open. We hope that the structural
	approach developed here will provide a useful starting point for its
	study in higher dimensions. In particular, a better understanding of the
	restrictions imposed by Ricci-flatness on the bracket three-form and on
	the isotypic decomposition of the isotropy representation may lead to
	new dimension-independent obstructions.

	\subsection*{Declaration on the use of artificial intelligence.} The research problem addressed in this article and the main directions of the investigation were conceived and established by the author. ChatGPT (OpenAI) was used as an auxiliary research tool through mathematical discussions, assistance in answering specific questions, and support in drafting and improving the manuscript. The author assumes full responsibility for the formulation of the mathematical results, the correctness of the proofs, and the accuracy of the bibliographical references.

\end{document}